\documentclass[11pt,reqno]{amsart}
\usepackage[utf8]{inputenc}
\usepackage{amsopn,amssymb,mathrsfs,xcolor,url,enumitem,accents,marginnote}
\usepackage[abbrev]{amsrefs} 
\usepackage[a4paper,lmargin=3cm,rmargin=3cm,tmargin=4cm,bmargin=4cm,marginparwidth=2.8cm,marginparsep=1mm]{geometry} 
\usepackage[bookmarks=true,hyperindex,pdftex,colorlinks,citecolor=blue]{hyperref} 

\makeatletter
\@namedef{subjclassname@2020}{\textup{2020} Mathematics Subject Classification}
\makeatother

\makeatletter
\renewcommand{\tocsection}[3]{%
  \indentlabel{\@ifnotempty{#2}{\bfseries\ignorespaces#1 #2\quad}}\bfseries#3}
\renewcommand{\tocsubsection}[3]{%
  \indentlabel{\@ifnotempty{#2}{\ignorespaces#1 #2\quad}}#3}

\newcommand\@dotsep{4.5}
\def\@tocline#1#2#3#4#5#6#7{\relax
  \ifnum #1>\c@tocdepth 
  \else
    \par \addpenalty\@secpenalty\addvspace{#2}%
    \begingroup \hyphenpenalty\@M
    \@ifempty{#4}{%
      \@tempdima\csname r@tocindent\number#1\endcsname\relax
    }{%
      \@tempdima#4\relax
    }%
    \parindent\z@ \leftskip#3\relax \advance\leftskip\@tempdima\relax
    \rightskip\@pnumwidth plus1em \parfillskip-\@pnumwidth
    #5\leavevmode\hskip-\@tempdima{#6}\nobreak
    \leaders\hbox{$\m@th\mkern \@dotsep mu\hbox{.}\mkern \@dotsep mu$}\hfill
    \nobreak
    \hbox to\@pnumwidth{\@tocpagenum{\ifnum#1=1\bfseries\fi#7}}\par
    \nobreak
    \endgroup
  \fi}
\AtBeginDocument{%
\expandafter\renewcommand\csname r@tocindent0\endcsname{0pt}
}
\def\l@subsection{\@tocline{2}{0pt}{2.5pc}{5pc}{}}
\makeatother

\newtheorem{theorem}{Theorem}[section]
\newtheorem{corollary}[theorem]{Corollary}
\newtheorem{lemma}[theorem]{Lemma}
\newtheorem{proposition}[theorem]{Proposition}
\newtheorem{problem}[theorem]{Problem}

\theoremstyle{definition}
\newtheorem{definition}[theorem]{Definition}
\newtheorem{example}[theorem]{Example}

\newtheorem{remark}[theorem]{Remark}

\newcommand{\cl}[1]{\ensuremath{\overline{{#1}}}}
\newcommand{\cdet}{(P)}
\newcommand{\da}[2]{\ensuremath{\langle{#1},{#2}\rangle}}
\newcommand{\DEL}[2]{\ensuremath{\mathbf{\Delta}^{#1}_{#2}}}
\newcommand{\embed}[1]{\hookrightarrow^{#1}}
\newcommand{\ep}{\varepsilon}
\newcommand{\free}[1]{\ensuremath{\mathcal{F}({#1})}}

\newcommand{\IF}{\ensuremath{\mathbf{IF}}}
\newcommand{\map}[3]{\ensuremath{{#1}:{#2}\to{#3}}}
\newcommand{\n}[1]{\ensuremath{\left\|{#1}\right\|}}
\newcommand{\ndot}{\ensuremath{\left\|\cdot\right\|}}
\newcommand{\pel}{\ensuremath{\mathbf{P}}}
\newcommand{\PI}[2]{\ensuremath{\mathbf{\Pi}^{#1}_{#2}}}
\newcommand{\pn}[2]{\ensuremath{\left\|{#1}\right\|_{#2}}}
\newcommand{\pndot}[1]{\ensuremath{\left\|\cdot\right\|_{#1}}}
\newcommand{\prsb}{\mathcal{B}}

\newcommand{\Q}{\mathbb{Q}}
\newcommand{\R}{\mathbb{R}}
\newcommand{\restrict}[1]{\ensuremath{\mathord{\upharpoonright}_{#1}}}
\newcommand{\se}{\mathcal{SB}}
\newcommand{\set}[2]{\ensuremath{\left\{{#1}\;:\;\,{#2}\right\}}}

\newcommand{\SIG}[2]{\ensuremath{\mathbf{\Sigma}^{#1}_{#2}}}
\newcommand{\Tr}{\mathbf{Tr}}
\newcommand{\ury}{\mathbb{U}}
\newcommand{\vs}{\mathcal{R}}
\newcommand{\vsc}{\vs_{\mathrm{cpt}}}
\newcommand{\vspro}{\vs_{\mathrm{pro}}}
\newcommand{\vsub}{\vs_{\mathrm{ub}}}
\newcommand{\vsud}{\vs_{\mathrm{ud}}}
\newcommand{\vsuup}{\vs_{\mathrm{uup}}}
\newcommand{\vsd}{\vs_{\mathrm{dis}}}
\newcommand{\vspu}{\vs_{\mathrm{p1u}}}

\newcommand{\vsulc}{\vs_{\mathrm{ulc}}}
\newcommand{\wone}{\omega_1}
\newcommand{\WF}{\ensuremath{\mathbf{WF}}}

\DeclareMathOperator{\aspan}{span}
\DeclareMathOperator{\diam}{diam}
\DeclareMathOperator{\dom}{dom}
\DeclareMathOperator{\Lip}{Lip}
\DeclareMathOperator{\ran}{ran}
\DeclareMathOperator{\Sz}{Sz}
\DeclareMathOperator{\D}{D}

\renewcommand{\geq}{\geqslant}
\renewcommand{\leq}{\leqslant}

\numberwithin{equation}{section}

\allowdisplaybreaks

\begin{document}
\title{Lipschitz-free spaces and descriptive set theory}
\author[R. J. Smith]{Richard J. Smith}
\address[R. J. Smith]{School of Mathematics and Statistics, University College Dublin, Belfield, Dublin 4, Ireland}
\email{richard.smith@maths.ucd.ie}

\begin{abstract}
We introduce a descriptive set-theoretic framework for the study of separable Lipschitz-free spaces. We show how descriptive set-theoretic arguments can be used to prove and build on a series of recent universality, non-embedding and non-isomorphism results of Basset, Lancien and Proch\'azka, which they obtained using the weak-fragmentability and dentability indices. This article, which is a survey for the most part, expands on recent work of the author, and developed from a 3-lecture mini-course given at the `Lipschitz-free spaces and metric geometry' Summer School, Westlake University, Hangzhou, China, July 2026.
\end{abstract}

\maketitle
\tableofcontents

\section{Introduction}

Given Banach spaces $X$ and $Y$, we write $X \embed{} Y$ and $X \embed{1} Y$ when $X$ is linearly isomorphic or isometric to a subspace of $Y$, respectively. We say that $Y$ is (isomorphically) universal for a class $\mathcal{C}$ of Banach spaces if $X \embed{} Y$ whenever $X \in \mathcal{C}$. The use of descriptive set theory in Banach space theory originates in the work of Bourgain \cite{bourgain:79,bourgain:80}. He proved that if $Y$ is separable and universal for the class of $C(K)$-spaces, where $K$ is a countable compact Hausdorff space, or universal for the class of separable reflexive Banach spaces, then $Y$ is universal for the class of all separable Banach spaces.

Bossard set up the first framework for the study of separable Banach spaces via descriptive set-theoretic methods in his PhD thesis \cite{bossard:94}; most of the results therein were published in \cite{bossard:02}. He chose as his framework the (Effros Borel) space $\mathcal{SE}$ of closed linear subspaces of $C(2^\omega)$, where $2^\omega$ is the Cantor set. According to a classical result of Banach, $X \embed{1} C(2^\omega)$ whenever $X$ is separable. Hence every such $X$ has isometric representatives in $\mathcal{SE}$, which means that we can study the proper class of separable Banach spaces and its common subclasses (reflexive spaces, spaces with separable dual, etc.)~using descriptive set theory, despite the fact that none of them are sets. For example, he could recover Bourgain's universality result about reflexive spaces using Suslin's fundamental theorem that an analytic and coanalytic set must be Borel (see \cite[Theorem 3.2]{bossard:02}); following \cite[p.~31]{dodos:10}, hereafter we refer to this as Bossard's reduction argument. After Bossard's work, this approach matured into a fully-fledged theory which boasts many important results, particularly concerning universality; see e.g.~the monograph \cite{dodos:10}.

Meanwhile, over the last couple of decades, the theory of Lipschitz-free (hereafter free) spaces has become a very popular topic of study in the functional analysis community. While the origins of the theory date to the work of Arens and Eells \cite{arens:eells:56}, the starting point for most contemporary researchers are the influential monographs of Weaver \cite{weaver:99,weaver:18} and the papers of Godefroy and Kalton \cite{godefroy:kalton:03,kalton:04}. During this time free spaces have acquired a reputation for being `easy to define but hard to analyse'. In particular, it can be difficult to decide whether two separable free spaces are linearly isomorphic or not. For example, it is a non-trivial task to show that there exists a uncountable family of pairwise non-isomorphic separable free spaces \cite{hajek:lancien:pernecka:16}, a fact that we will see again in different guises below.

The use of ordinal-valued indices in Banach space theory goes back nearly 60 years to the work of Szlenk \cite{szlenk:68}, who proved that if the separable space $Y$ is universal for the class of separable reflexive spaces then $Y^*$ must be non-separable (a result improved by Bourgain as we saw above). Given a separable Banach space $X$, the Szlenk index $\Sz(X)$ is a countable ordinal if $X^*$ is separable, and is set to $\infty$ otherwise. Intuitively, $\Sz(X)$ measures how difficult it is for $X^*$ to be separable; it is redolent of the classical Cantor-Bendixson rank of a countable compact set in that the ordinal it outputs measures how long it takes for a certain derivation process (applied to the dual unit ball $B_{X^*}$ in the $w^*$-topology) to be exhausted. It has the key property that $\Sz(X) \leq \Sz(Y)$ whenever $X \embed{} Y$, which makes it highly useful for establishing non-embedding and non-isomorphism results.

Since then various cousins of the Szlenk index have emerged; see e.g.~\cite{lancien:93,lancien:06}. We mention two of them. The weak-fragmentability index $\Phi$ and the dentability index $\D$ are based on derivation processes applied to the unit ball $B_X$ of $X$ in the $w$-topology; for a separable space $X$,  $\Phi(X) < \wone$ and $(\Phi(X) \leq)\D(X)<\wone$ if and only if $X$ has the so-called point of continuity property (PCP) and $X$ has the Radon-Nikod\'ym property (RNP), respectively (and are set to be $\infty$ otherwise). For these indices to be countable it is not necessary for $X^*$ to be separable, which is important for free spaces because they only have separable duals when they are finite-dimensional. As with the Szlenk index, $\Phi(X) \leq \Phi(Y)$ and $\D(X) \leq \D(Y)$ whenever $X \embed{} Y$.

Recently, the weak-fragmentability and dentability indices were used to establish several important results in free space theory; these appear in the thesis of E.~Basset \cite{basset:26} and in \cite{basset:25,basset:lancien:prochazka:26}. We denote by $\free{M}$ the free space over the metric space $M$. Recall from \cite[Theorem 4.6]{aliaga:gartand:petitjean:prochazka:22} that, for a complete metric space $M$, $\free{M}$ has the RNP if and only if $L_1 \not\embed{} \free{M}$, which is if and only if $M$ is purely-1-unrectifiable (p1u). It was pointed out in \cite[Remark 1.1]{basset:25} that, because $X$ has the PCP implies $L_1 \not\embed{} X$, for free spaces the PCP and RNP are equivalent (and equivalent to the complete space $M$ being p1u). One of the main results in \cite{basset:25} was to show that there exist countable complete (hence p1u) metric spaces whose free spaces have arbitrarily high weak-fragmentability index.

\begin{theorem}[{\cite[Theorem 3.7]{basset:25}}]\label{th:basset_frag_unb} Given $\alpha<\wone$, there exists a countable complete metric space $C$ such that $\Phi(\free{C}) \in (\alpha,\wone)$.
\end{theorem}

This result has a bounty of important corollaries. Given metric spaces $M$ and $N$, in the same vein as above we write $M \embed{} N$ if $M$ is Lipschitz isomorphic to a subspace of $N$, and we say that $N$ is (Lipschitz) universal for a class $\mathcal{C}$ of metric spaces if $M \embed{} N$ whenever $M\in\mathcal{C}$.

\begin{corollary}[{\cite[Corollary 4.1]{basset:25}}]\label{co:basset_not_p1u}  If the complete separable space $N$ is universal for the class of countable complete metric spaces, then $N$ is not p1u. 
\end{corollary}

The argument follows the same line as the one introduced by Szlenk. If such $N$ is universal for the class of countable complete metric spaces, then (by Theorem \ref{th:free_embedding} \ref{eq:embed} below) $\free{C} \embed{} \free{N}$ (and thus $\Phi(\free{C}) \leq \Phi(\free{N})$) whenever $C$ is countable and complete. However, by Theorem \ref{th:basset_frag_unb}, this implies $\alpha < \free{N}$ for all $\alpha<\wone$, which means that $\free{N}$ must fail the PCP and thus $N$ cannot be p1u.

A second corollary improved the result of \cite{hajek:lancien:pernecka:16} about the uncountable family of pairwise non-isomorphic separable free spaces. It is an immediate consequence of Theorem \ref{th:basset_frag_unb}.

\begin{corollary}[{\cite[Corollary 4.2]{basset:25}}]\label{co:basset_unc_family} There exists an uncountable family of countable complete metric spaces whose free spaces are pairwise non-isomorphic.
\end{corollary}

A third corollary answered negatively the known problem of whether, given a separable metric space $M$, there exists a compact metric space $K$ such that $\free{M} \cong \free{K}$, where $\cong$ stands for linear isomorphism.

\begin{corollary}[{\cite[Corollary 4.3]{basset:25}}]\label{co:basset_compact}
There exists a countable complete metric space $C$ such that $\free{C} \not\cong \free{K}$ whenever $K$ is a compact metric space.
\end{corollary}

Again the argument hinges on the weak-fragmentability index. It can be shown (see \cite[p.~99]{basset:25}) that if $K$ is compact and p1u then $\Phi(\free{K}) \leq \omega$. So if $K$ is compact and $\free{K}\cong\free{C}$ for some countable complete space $C$, then as the PCP is stable under isomorphism $K$ must be p1u, giving $\Phi(\free{C}) = \Phi(\free{K}) \leq \omega$. Since there exist such $C$ satisfying $\Phi(\free{C}) > \omega$, the result follows.

These results were improved shortly thereafter in \cite{basset:lancien:prochazka:26}, which includes a study of countable complete discrete metric spaces and their relationship to the dentability index $\D$.

\begin{theorem}[{\cite[Theorem 4.1]{basset:lancien:prochazka:26}}]\label{th:blp_dent_unb} Given $\alpha<\wone$, there exists a countable complete discrete metric space $D$ such that $\D(\free{D}) \in (\alpha,\wone)$.
\end{theorem}

\begin{corollary}[{\cite[Corollary 4.7]{basset:lancien:prochazka:26}}]\label{co:blp_not_p1u}  If the complete separable space $N$ is universal for the class of countable complete discrete metric spaces, then $N$ is not p1u. 
\end{corollary}

\begin{corollary}[{\cite[Corollary 4.6]{basset:lancien:prochazka:26}}]\label{co:blp_unc_family} There exists an uncountable family of countable complete discrete metric spaces whose free spaces are pairwise non-isomorphic.
\end{corollary}

For the last corollary we recall that $(M,d)$ is uniformly discrete if $\inf_{x \neq y \in M} d(x,y)>0$, and proper if its closed bounded subsets are compact, or equivalently if every bounded sequence has a convergent subsequence.

\begin{theorem}[{\cite[Corollary 4.8]{basset:lancien:prochazka:26}}]\label{co:blp_proper}
There exists a countable complete discrete metric space $D$ such that $\free{D} \not\hookrightarrow \free{M}$ whenever $M$ is uniformly discrete or proper and p1u. If $M$ is proper than $\free{D} \not\cong \free{M}$.
\end{theorem}

I first heard about the results in \cite{basset:25,basset:lancien:prochazka:26} in a talk given by E.~Basset at the Banff International Research Station workshop on Functional and Metric Analysis and their Interactions, held at the Institute of Mathematics, University of Granada, Spain, in May 2025. Having in mind the results of Szlenk, Bourgain, Bossard and others, it occurred to me that it might be possible to build on the results in \cite{basset:25,basset:lancien:prochazka:26} and shed more light on embeddings and isomorphisms between separable free spaces in general by starting a programme to study them using descriptive set-theoretic methods. To date, this programme has resulted in the papers \cite{smith:27a,smith:27b}, and I gave a mini-course on the topic at the `Lipschitz-free spaces and metric geometry' Summer School, Westlake University, Hangzhou, China, in July 2026. The mini-course concentrated on proving a result concerning the bounded approximation property (BAP) \cite[Theorem 1.3]{smith:27b} (see Theorem \ref{th:fail_BAP_simple} below). This article, which has developed from that mini-course, is mostly a survey (but contains some new results), and can be thought of as an expanded version of \cite{smith:27b}. Because the mini-course was geared towards PhD students, this article is designed to be accessible to the same cohort. As well as covering the BAP result mentioned above, we show how Corollaries \ref{co:blp_not_p1u} and \ref{co:blp_proper} can be improved on, and how Corollary \ref{co:blp_unc_family} can be recovered, using descriptive set-theoretic methods rather than using the indices above in what we will call `index arguments'.

The next four theorems are proved using Bossard's reduction argument. The first two results generalise Corollary \ref{co:blp_not_p1u}.

\begin{theorem}[{\cite[Theorem 1.1]{smith:27b}}]\label{th:universal_1}
Let $X$ be a separable Banach space that is universal for the class of free spaces over countable complete discrete metric spaces. Then $X$ is universal for the class of separable Banach spaces.
\end{theorem}

\begin{theorem}[{\cite[Theorem 1.2]{smith:27b}}]\label{th:universal_2}
Let $M$ be a complete separable metric space that is universal for the class of countable complete discrete metric spaces. Then $M$ is universal for the class of separable metric spaces.
\end{theorem}

During the course of proving these results we will see how Corollary \ref{co:blp_unc_family} can be recovered. Third is the result on the BAP, proved in the mini-course.

\begin{theorem}[{\cite[Theorem 1.3]{smith:27b}}]\label{th:fail_BAP_simple}
There exists a countable complete discrete metric space $D$ such that $\free{D}$ fails the BAP. Moreover, $\free{D}$ has the RNP but is not isomorphic to a dual space.
\end{theorem}

That $\free{D}$ has the RNP follows as $D$ is countable and complete, hence p1u. Concerning the assertion about dual spaces, see Section \ref{subsec:dual}.

To introduce the last result, which is new and generalises Corollary \ref{co:blp_proper}, we require a property of metric spaces that is possessed by both uniformly discrete and proper metric spaces (but not by every complete discrete metric space). We say that a metric space $M$ is uniformly locally compact if there exists $r>0$ such that the closure $\cl{B}(x,r)$ of the open ball $B(x,r)$ is compact whenever $x \in M$. This class has been studied before (see e.g.~\cite{beer:08,garrido:merono:14}) but it is less well known and, as far as we know, it hasn't featured to date in the free space context (though spaces enjoying similar properties emerge in Weaver's work on duality and little Lipschitz spaces; see \cite[Proposition 4.32]{weaver:18}).

\begin{theorem}\label{th:unif_loc_compact}
There exists a countable complete discrete metric space $D$ such that $\free{D} \not\hookrightarrow \free{M}$ whenever $M$ is complete, uniformly locally compact and p1u. If $M$ is uniformly locally compact then $\free{D} \not\cong \free{M}$.
\end{theorem}

We should mention that the index arguments used to prove the results in \cite{basset:25,basset:lancien:prochazka:26} are delicate and often involve expert handling of heavy machinery from Banach space theory. We will avoid some of the work required by these index arguments by using descriptive set-theoretic arguments, however, it should be pointed out that we pay a price for doing so. The spaces $C$ and $D$ obtained in Theorems \ref{th:basset_frag_unb} and \ref{th:blp_dent_unb} are constructed explicitly, whereas the existence of many of the spaces obtained in this article can only be inferred indirectly; for example, no explicit description of the spaces found in our version of Corollary \ref{co:blp_unc_family}, or Theorem \ref{th:fail_BAP_simple}, is given.

The rest of the article is arranged as follows. Section \ref{sec:preliminaries} is devoted to setting out all the definitions and general theory needed later on. In Section \ref{sec:Polish_codings}, we introduce the two descriptive set-theoretic frameworks that we use to study the classes of infinite complete separable metric spaces and infinite-dimensional separable Banach spaces, respectively. Theorems \ref{th:universal_1} -- \ref{th:unif_loc_compact} are proved in Section \ref{sec:main_results}. We finish by presenting some further results.

\section{Preliminaries}\label{sec:preliminaries}

\subsection{General concepts and notation}

Standard Banach space notation is used throughout. For general Banach space theory we refer the reader to \cite{fabian:11,albiac:kalton:16}. All Banach spaces will be assumed to be real. The closed unit ball and dual space of a Banach space $X$ are denoted $B_X$ and $X^*$, respectively. Concerning Banach spaces, subspaces, operators, isomorphisms and isometries are treated in the linear sense by default. A subspace $W\subseteq X$ is called $\lambda$-complemented (where $\lambda \geq 1$) if there exists a projection $P$ on $X$ satisfying $\n{P}\leq\lambda$ and $PX=W$, and simply complemented if we don't care about the norm of the projection. As well as the notation $X\embed{} Y$ and $X\embed{1} Y$ defined above, we write $X \embed{c} Y$ and $X \embed{c,1} Y$ when $X$ is isomorphic to a complemented subspace of $Y$, and $X$ is isometric to a $1$-complemented subspace of $Y$, respectively. Furthermore we write $X \cong Y$ and $X \equiv Y$ when $X$ is isomorphic or isometric to $Y$, respectively. 

When considering general metric spaces, most of the above concepts have natural Lipschitz analogues. In this context, isomorphisms between metric spaces are treated in the Lipschitz sense. If $\map{\phi}{(M,d_M)}{(N,d_N)}$ is a Lipschitz map between metric spaces, we define its Lipschitz constant in the standard manner:
\[
 \Lip(\phi) = \sup\set{\frac{d_N(f(x),f(y))}{d_M(x,y)}}{x,y \in M,\,x \neq y}.
\]
We say that $\phi$ is $\lambda$-Lipschitz if $\Lip(\phi) \leq \lambda$. We recall the fundamental extension theorem of McShane for real-valued Lipschitz maps \cite[Theorem 1.33]{weaver:18}: given a metric space $M$, a subset $A \subseteq M$ and a Lipschitz map $\map{f}{A}{\R}$, there exists $\map{g}{M}{\R}$ satisfying $g\restrict{A}=f$ and $\Lip(g)=\Lip(f)$.

A subspace $A$ of a metric space $M$ is called a $\lambda$-retract of $M$ (where $\lambda \geq 1$) if there exists a $\lambda$-Lipschitz retraction $\map{r}{M}{M}$ such that $r(M)=A$. When we don't care about the value of $\lambda$, we say that $A$ is simply a Lipschitz retract of $M$. Given metric spaces $M$ and $N$, we write $M \embed{} N$, $M \embed{r} N$, $M \embed{1} N$ and $M \embed{r,1} N$ if $M$ is isomorphic to a subspace of $N$, isomorphic to a retract of $N$, isometric to a subspace of $N$ and isometric to a $1$-retract of $N$, respectively. The notation $M \cong N$ and $M \equiv N$ mean the same as above, with `linear' replaced by `Lipschitz'; likewise for the notion of isomorphic universality.

A metric space $M$ is called purely-1-unrectifiable (p1u) if $\mathcal{H}^1(f(A))=0$ whenever $A \subseteq \R$ and $\map{f}{A}{M}$ is Lipschitz, where $\mathcal{H}^1$ denotes one-dimensional Hausdorff measure. We will adopt the following equivalent formulation which follows from work of Kirchheim \cite{kirchheim:94}; see \cite[Corollary 1.12]{aliaga:gartand:petitjean:prochazka:22}. Let $\mathfrak{m}$ denote Lebesgue measure on $\R$. We say that $M$ admits a curve fragment if $K \embed{} M$ for some compact $K\subseteq \R$ satisfying $\mathfrak{m}(K)>0$. Then $M$ is p1u if and only if it admits no curve fragments.

The Radon-Nikod\'ym property (RNP) is a central concept in Banach space theory that has been studied for many decades \cite{diestel:uhl:77}. Originally defined in terms of a vector version of the classical Radon-Nikod\'ym theorem for measures, the RNP now has a rich assortment of equivalent formulations. Although we won't use it directly, we give the following well-known geometric formulation. Let $A$ be a non-empty bounded subset of a Banach space $X$. We say that $A$ is dentable if, given $\ep>0$, there exists $f \in X^*$ and $\alpha \in \R$ such that $\diam(S) < \ep$, where $S$ is the non-empty weakly open `slice' of $A$ given by $S=\set{x \in A}{f(x) > \alpha}$. A Banach space $X$ has the RNP if and only if every such subset $A$ of $X$ is dentable. This is the means by which the dentability index relates to the RNP. The RNP is preserved by isomorphisms, passes to closed subspaces, and separable dual spaces have the RNP.

\subsection{Lipschitz-free spaces}\label{subsec:free}

As with much of the contemporary literature on free spaces, we base the material in this section on the approach developed by Kadets \cite{kadets:85} and adopted later by Godefroy and Kalton (who coined the term `Lipschitz-free space') \cite{godefroy:kalton:03}. The starting point of this approach is to define $\free{M}$ as a certain closed linear subspace of the dual of the Lipschitz space over $M$. The free space over $M$ can also be defined as the completion of the space of molecules of $M$ introduced by Arens and Eells \cite{arens:eells:56}; this is the approach taken by Weaver \cite{weaver:99,weaver:18} (when citing results from these sources we shall refer to the versions in \cite{weaver:18}), who calls free spaces Arens-Eells spaces and denotes them \AE$(M)$. An account of the development of these spaces over the decades, which includes some names not mentioned here, can be found in \cite[Section 1.6]{ostrovska:ostrovskii:19}, wherein free spaces are called transportation cost spaces. Much of the material below can also be found in Section 4.1 of the recent monograph \cite{baudier:lancien:26}.

Given a metric space $(M,d)$ with fixed `base point' $0_M$, and a Banach space $(X,\ndot)$, we define $\Lip_0(M,X)$ to be the Banach space of all Lipschitz functions $\map{f}{M}{X}$ such that $f(0_M)=0$, with norm given by
\[
 \pn{f}{L} := \Lip(f) = \sup\set{\frac{\n{f(x)-f(y)}}{d(x,y)}}{x,y \in M, x \neq y}.
\]
We call $\Lip_0(M):=\Lip_0(M,\R)$ the Lipschitz space over $M$. The canonical evaluation map $\map{\delta_M}{M}{\Lip_0(M)^*}$, defined by $\da{f}{\delta_M(x)}=f(x)$, $x \in M$, $f \in \Lip_0(M)$, is an isometric embedding:~given $x,y \in M$, the inequality $\n{\delta_M(x)-\delta_M(y)} \leq d(x,y)$ is immediate and, upon defining $f \in B_{\Lip_0(M)}$ by $f(u)=d(u,y)-d(0_M,y)$, $u\in M$, we have
\[
\n{\delta_M(x)-\delta_M(y)} \geq f(x)-f(y) = d(x,y).
\]
It is clear that $\delta_M(0_M)=0$, and $\delta_M(M\setminus\{0_M\})$ is a linearly independent set. Indeed, take distinct $x_1,\ldots,x_n \in M\setminus\{0_M\}$ and $a_1,\ldots,a_n \in \R$ such that $\sum_{i=1}^n a_i\delta(x_i)=0$. Given $j \in \{1,\ldots,n\}$, consider some $f \in \Lip_0(M)$ such that $f(x_j)=1$ and $f(x_i)=0$, $i\neq j$.

\begin{definition}[{\cite[Definition 1.1]{godefroy:kalton:03},\,\cite[p.~30]{kadets:85}}]\label{df:free}
The Lipschitz-free (hereafter free) Banach space over $M$ is defined by
\[
 \free{M} = \cl{\aspan}(\delta_M(M)) \subseteq \Lip_0(M)^*.
\]
\end{definition}

By the linear independence of $\delta_M(M\setminus\{0_M\})$, evidently $\free{M}$ is infinite-dimensional if and only if $M$ is infinite. It is also obvious from the definition that if $\free{M}$ is separable then $M$ is separable, and the converse follows by considering the $\Q$-linear span of $\delta_M(M)$. 

Arguably the most important property of free spaces is their universal property, which is reminiscent of that of a free group (hence the term `Lipschitz-free'). It is encapsulated by the next theorem. Let $B(U,V)$ denote the space of bounded linear operators between the normed spaces $U$ and $V$.

\begin{theorem}[{\cite[Corollary 2]{kadets:85}, \cite[Theorem 3.6]{weaver:18}}]\label{th:universal}
There is a unique surjective linear isometry $\map{W}{\Lip_0(M,X)}{B(\free{M},X)}$ satisfying $f = Wf \circ \delta_M$, $f \in \Lip_0(M,X)$.
\end{theorem}

\begin{proof}[Sketch proof]
 Let $f \in \Lip_0(M,X)$. Given the above linear independence, we can legitimately define $W_0f \in B(\aspan(\delta_M(M)),X)$ by
 \[
  W_0f\bigg( \sum_{i=1}^n a_i\delta(x_i) \bigg) = \sum_{i=1}^n a_i f(x_i), \quad x_1,\ldots,x_n \in M \text{ distinct, }a_1,\ldots,a_n \in \R.
 \]
 It is easy to check that $\n{W_0 f} = \pn{f}{L}$, hence it can be extended continuously to $Wf \in B(\free{M},X)$ having the same norm.
\end{proof}

The applications of this result are legion. For example, setting $X=\R$ above shows straightaway that $\Lip_0(M) \equiv \free{M}^*$. Secondly, we can use it to give two standard examples of free spaces isometric to classical Banach spaces.

\begin{example}[{\cite[Proposition 6]{kadets:85},\,\cite[Examples 3.10 and 3.11]{weaver:18}}]\label{ex:free}~
\begin{enumerate}[label={\upshape{(\roman*)}}]
 \item\label{ex:spider} Consider the metric $d$ on $\omega$ by defining for $i \neq j$
 \[
  d(i,j) = \begin{cases}
            1 & \text{if }i\neq 0=j \text{ or }i=0\neq j,\\
            2 & \text{if }0 \neq i,j,
           \end{cases}
 \]
 with base point $0$. Define the isometric embedding $\map{\phi}{(\omega,d)}{\ell_1}$ by $\phi(0)=0$ and $\phi(i)=e_i$, $i\neq 0$ (where the $e_i$ form the usual basis of $\ell_1$). Then it can be checked that the linear map $\map{W\phi}{\free{\omega,d}}{\ell_1}$ is a surjective isometry.
 \item\label{ex:L1} Let $I=[0,1]$ or $I=[0,\infty)$, with the usual metric and base point $0$. Define the isometric embedding $\map{\phi}{I}{L_1(I)}$ by $\phi(x)=\mathbf{1}_{[0,x]}$, $x\in I$. Then as above $\map{W\phi}{\free{I}}{L_1(I)}$ is a surjective isometry.
\end{enumerate}
\end{example}

 Another ubiquitous application is the generation of linear maps between free spaces using Lipschitz maps between the underlying metric spaces (see e.g.~\cite[Theorem 3]{kadets:85}). Given a Lipschitz map $\map{\phi}{M}{N}$ such that $\phi(0_M)=0_N$, we have $\delta_N \circ \phi \in \Lip_0(M,\free{N})$, so according to Theorem \ref{th:universal}, there is a linear operator $\map{T}{\free{M}}{\free{N}}$ satisfying $\n{T}=\Lip(\delta_N \circ \phi)=\Lip(\phi)$ and $\delta_N \circ \phi = T \circ \delta_M$. If $\phi$ is a surjective Lipschitz isomorphism then, by applying the above argument to $\phi^{-1}$ we quickly conclude that $T$ is a surjective linear isomorphism and thus $\free{M} \cong \free{N}$. If moreover $\phi$ is a surjective isometry then so is $T$, whence $\free{M} \equiv \free{N}$. However, the converses of these statements fail dramatically. For example, $\free{[0,1]} \equiv L_1([0,1]) \equiv L_1([0,\infty)) \equiv \free{[0,\infty)}$ by Example \ref{ex:free} \ref{ex:L1}, but clearly $[0,1] \not\cong [0,\infty)$. A lot of information about the metric space is lost when passing to its free space.

\begin{theorem}[{\cite[Proposition 3]{kadets:85},\,\cite[Theorem 3.7]{weaver:18}}]\label{th:subspace}
Let $0_M = 0_A \in A \subseteq M$. Then $\free{A} \equiv \cl{\aspan}(\delta_M(A)) \subseteq \free{M}$.
\end{theorem}

\begin{proof}
Let $\map{T}{\free{A}}{\free{M}}$ be as above, where $\map{\phi}{A}{M}$ is the canonical embedding. Then $\n{T}=1$ and $\delta_M = T \circ \delta_A$. To finish, it suffices to show that $\n{Tm} \geq \n{m}$ whenever $m\in\free{A}$. Given $f \in B_{\Lip_0(A)}$, there exists $g \in B_{\Lip_0(M)}$ such that $g\restrict{A}=f$ by McShane's extension theorem. Hence $\da{f}{\delta_A(x)}=\da{g}{\delta_M(x)}=\da{g}{T\delta_A(x)}$ whenever $x \in A$, which by linearity and continuity implies $\n{Tm} \geq \da{g}{Tm} = \da{f}{m}$ whenever $m\in\free{A}$.
\end{proof}

Hereafter, whenever $0_M = 0_A \in A \subseteq M$, we identify $\free{A}$ with the subspace of $\free{M}$ furnished by Theorem \ref{th:subspace}. As a particular application, we see that if $M$ is a metric space and $\cl{M}$ denotes its completion (with the same base point), then by density $\free{M} = \cl{\aspan}(\delta_{\cl{M}}(M))=\free{\cl{M}}$. In other words, the free spaces over a metric space and its completion are the same.

The rest of the section will be spent establishing the following very well-known result. There are obvious variants of the two implications stated below that one can prove, but we won't be needing them.

\begin{theorem}[{cf.~\cite[Theorem 3 and Proposition 4]{kadets:85}}]\label{th:free_embedding}~
\begin{enumerate}[label={\upshape{(\roman*)}}]
 \item\label{eq:embed} If $M \embed{} N$ then $\free{M} \embed{} \free{N}$.
 \item\label{eq:embed_retract} If $M \embed{1,r} N$ then $\free{M} \embed{1,c} \free{N}$.
 \end{enumerate}
\end{theorem}

This theorem is not an immediate consequence of Theorems \ref{th:universal} and \ref{th:subspace} because we have to account for the possibility that a general Lipschitz embedding $\map{\phi}{M}{N}$ may not satisfy $\phi(0_M)=0_N$. Fortunately the next proposition, which facilitates a change of base point via a linear isometry, and is again very well-known, makes this apparent difficulty go away. When we have a new base point $0_M' \in M$, denote by $\free{M,0_M'}$ and $\map{\delta_M'}{M}{\free{M,0_M'}}$ the corresponding free space and canonical embedding. The following result dates at least to \cite[p.~20]{weaver:99}, where the given isometry acts between the corresponding dual spaces. It is easily seen that it is $w^*$-$w^*$-continuous and thus a dual isometry, whose predual matches the one below (Weaver does not require the predual isometry as the alternative definition of free space as \AE$(M)$ does not need a base point).

\begin{proposition}[{\cite[p.~36]{weaver:18}}]\label{pr:change_base_point}
Given $0_M' \in M$, we have $\free{M} \equiv \free{M,0_M'}$. 
\end{proposition}

\begin{proof}
Define $\map{\phi}{M}{\free{M,0_M'}}$ by $\phi(x) = \delta_M'(x) - \delta_M'(0_M)$, $x \in M$. Then 
\[
\n{\phi(x)-\phi(y)}=\n{\delta_M'(x)-\delta_M'(y)}=d(x,y), \quad x,y \in M,
\]
and $\phi(0_M)=0$, so by Theorem \ref{th:universal} there is a linear map $\map{J}{\free{M}}{\free{M,0_M'}}$ satisfying $\n{J}=1$ and $J\delta_M(x)=\delta_M'(x)-\delta_M'(0_M)$, $x \in M$. Likewise, there is a linear map $\map{J'}{\free{M,0_M'}}{\free{M}}$ satisfying $\n{J'}=1$ and $J'\delta_M'(x) = \delta_M(x)-\delta_M(0_M')$, $x\in M$. Clearly $J'=J^{-1}$.
\end{proof}

\begin{proof}[Proof of Theorem \ref{th:free_embedding}]
To prove \ref{eq:embed}, let $\map{\phi}{M}{N}$ be an injective Lipschitz map with Lipschitz inverse. Set $0_N' = \phi(0_M)$ and take the isometry $\map{J}{\free{N,0_N}}{\free{N,0_N'}}$ provided by Proposition \ref{pr:change_base_point}. By Theorem \ref{th:universal} applied to $\phi$, and Theorem \ref{th:subspace}, there is a linear isomorphism $\map{T}{\free{M}}{\free{\phi(M),0_N'} \subseteq \free{N,0_N'}}$; now consider $J^{-1}T$.

To prove \ref{eq:embed_retract}, take $\phi,T$ and $J$ as above, where we assume $\phi$ is an isometry, and let $\map{r}{N}{N}$ be a $1$-Lipschitz retraction onto $\phi(M)$. As $\phi$ is an isometry, so is $T$. Again by Theorem \ref{th:universal}, this time applied to $r$, and Theorem \ref{th:subspace}, there is a linear map $\map{P}{\free{N,0_N'}}{\free{\phi(M),0_N'}}$ with $\n{P}=\Lip(r)=1$ and $\delta_N \circ r = P \circ \delta_N$. Because $r$ is a retraction, $P$ is a projection. Hence $\free{M} \equiv J^{-1}T\free{M}$ and the latter is $1$-complemented in $\free{N}$ by the projection $Q:=J^{-1}PJ$.
\end{proof}

\subsection{Approximation properties}\label{subsec:approximation}

Grothendieck was the first person to introduce and systematically study the approximation property and some of its variants  as we know them today \cite[Section 5]{grothendieck:55}. For a comprehensive introduction to this topic, see the survey \cite{casazza:01}.

\begin{definition}\label{df:AP}
Let $X$ be a Banach space. We say that
\begin{enumerate}[label={\upshape{(\roman*)}}]
\item $X$ has the approximation property (AP) if, given $\ep>0$ and a compact subset $K \subseteq X$, there is a finite-rank linear operator $\map{T}{X}{X}$ such that $\n{Tx-x} \leq \ep$ whenever $x \in K$;
\item $X$ has the $\lambda$-bounded approximation property ($\lambda$-BAP) if there is $\lambda \geq 1$ such that we can always choose the operators $T$ above to satisfy $\n{T} \leq \lambda$;
\item $X$ has the bounded approximation property (BAP) if $X$ has the $\lambda$-BAP for some $\lambda \geq 1$;
\item $X$ has the metric approximation property (MAP) if it has the $1$-BAP.
\end{enumerate}
\end{definition}

By considering total boundedness and a straightforward approximation argument, $X$ has the $\lambda$-BAP if and only if, given $\ep>0$ and a finite subset $F \subseteq X$, there is a finite-rank linear operator $\map{T}{X}{X}$ such that $\n{T}\leq\lambda$ and $\n{Tx-x} \leq \ep$ whenever $x \in F$. It is plain that every Banach space with a Schauder basis has the BAP:~simply set $\lambda =\sup_n\n{P_n}<\infty$, where $(P_n)$ is the sequence of uniformly bounded projections corresponding to the basis (that the converse fails is a deep result of Szarek \cite{szarek:87}). It is easy to see that the AP and BAP are preserved by linear isomorphisms and pass to complemented subspaces, while the $\lambda$-BAP is preserved by linear isometries and passes to $1$-complemented subspaces.

Whether every Banach space had the AP was a major open problem that was eventually solved in the negative by Enflo.

\begin{theorem}[{\cite[Theorem 1]{enflo:73}}]\label{th:AP_fail}
There is a separable reflexive Banach space $E$ failing the AP (and thus also fails to have a Schauder basis).
\end{theorem}

Shortly after this result appeared there came a host of other important counterexamples and simplifications of Enflo's original construction. For example, there is a separable Banach space having the AP but failing the BAP \cite{figiel:johnson:73}, and there are subspaces of $\ell_p$, $p>2$, that fail the AP \cite{davie:73,figiel:73}. The latter result demonstrates that the AP and BAP do not pass to subspaces in general.

Approximation properties in the context of free spaces were first studied in \cite{godefroy:kalton:03}. Let $X$ be a Banach space and consider its free space $\free{X}$ and canonical evaluation map $\map{\delta}{X}{\free{X}}$. By applying the universal property to the identity map $I$ on $X$, we obtain a linear operator known as the barycentre map $\map{\beta}{\free{X}}{X}$, which satisfies $\beta \circ \delta = I$. While $\delta$ is an isometric embedding, straightforward examples reveal that $\delta(2x) \neq 2\delta(x)$ whenever $x \neq 0$, so $\delta$ fails to be linear. However, if $X$ is separable, one can use an averaging process to obtain a linear substitute for $\delta$. In Godefroy and Kalton's language, this means that every separable Banach space has the isometric lifting property.

\begin{theorem}[{\cite[Theorem 3.1]{godefroy:kalton:03}}]\label{th:lifting}
Let $X$ be a separable Banach space. Then there exists a linear map $\map{T}{X}{\free{X}}$ such that $\n{T}=1$ and $\beta \circ T = I$. Consequently, $X$ is isometric to $TX$, which is a $1$-complemented subspace of $\free{X}$ via the projection $T\beta$.
\end{theorem}

As the AP is preserved by isomorphisms and passes to complemented subspaces, we have the following immediate consequence.

\begin{corollary}[Godefroy, Kalton]\label{co:AP_fail} The separable free space $\free{E}$, where $E$ is Enflo's space from Theorem \ref{th:AP_fail}, fails the AP.
\end{corollary}

Here is another consequence of Theorem \ref{th:lifting}, observed in \cite{dutrieux:ferenczi:06}, that we will need later.

\begin{corollary}[{\cite[p.~1042]{dutrieux:ferenczi:06}}]\label{co:free_c0}
The space $\free{c_0}$ is universal for the class of separable Banach spaces.
\end{corollary}

\begin{proof}
By a result of Aharoni \cite{aharoni:74}, $M \embed{} c_0$ whenever $M$ is a separable metric space. Therefore, if $X$ is a separable Banach space, $X \embed{} \free{X} \embed{} \free{c_0}$ by Theorems \ref{th:lifting} and \ref{th:free_embedding} \ref{eq:embed}.
\end{proof}

One can replace $c_0$ above by any complete separable metric space that is universal for all separable metric spaces. A further consequence of Theorem \ref{th:lifting} is that if $\free{X}$ has the $\lambda$-BAP then so does $X$. Another of Godefroy and Kalton's key results was to show that the converse also holds.

\begin{theorem}[{\cite[Theorem 5.3]{godefroy:kalton:03}}]\label{th:BAP}
A Banach space $X$ has the $\lambda$-BAP if and only if $\free{X}$ has the $\lambda$-BAP.
\end{theorem}

Since then, approximation properties of free spaces have become a topic studied by a number of authors. We state a few results here to motivate Theorem \ref{th:fail_BAP_simple}; more information can be found in \cite{godefroy:24} and the introduction of \cite{smith:talimdjioski:23}, and references therein. The first result concerns countable compact metric spaces.

\begin{theorem}[{\cite[Theorem 3.1]{dalet:15}}]\label{th:compact_countable_MAP}
Let $K$ be a countable compact metric space. Then $\free{K}$ has the MAP.
\end{theorem}

The argument used in the proof of \cite[Theorem 3.1]{godefroy:kalton:03} has undergone several adaptations and refinements since it appeared. One such refinement can be used to show that, in contrast to Theorem \ref{th:compact_countable_MAP}, there exists a compact subset $K$ of Enflo's space $E$, homeomorphic to the Cantor set, such that $\free{K}$ fails the AP \cite{hajek:lancien:pernecka:16}.

The next result relies on the notion of so-called compactly determined properties. In the context of free spaces, a property {\cdet} of Banach spaces is said to be compactly determined if $\free{M}$ has {\cdet} whenever $\free{K}$ has {\cdet} for all compact $K\subseteq M$.

\begin{theorem}[{\cite[Corollary 2.8]{aliaga:nous:petitjean:prochazka:21}}]\label{th:discrete_AP}
The AP is compactly determined. Thus by Theorem \ref{th:compact_countable_MAP}, if $M$ is a complete scattered metric space then $\free{M}$ has the AP.
\end{theorem}

To the best of our knowledge, Theorem \ref{th:fail_BAP_simple} provides the first example of a complete separable p1u metric space whose free space has the AP but fails the BAP.

\begin{remark}\label{rm:BAP_not_compactly_determined}
Since every compact subset $K$ of a discrete metric space must be finite, $\free{K}$ trivially has a Schauder basis and the MAP for all such $K$. Thus Theorem \ref{th:fail_BAP_simple} shows that the BAP, MAP and the property of having a Schauder basis are not compactly determined.
\end{remark}

Theorem \ref{th:fail_BAP_simple} was also motivated by the following famous problem of Kalton.

\begin{problem}[{\cite[p.~185]{kalton:04}}]\label{pr:kalton}
Let $D$ be countable and uniformly discrete. Does $\free{D}$ have the BAP?
\end{problem}

Kalton had shown in \cite[Proposition 4.4]{kalton:04} that $\free{D}$ has the AP whenever $D$ is countable and uniformly discrete. The reader should consult \cite[Problem 4.1]{godefroy:24} for more information on Problem \ref{pr:kalton}. 

\begin{remark}\label{rm:openai}
A negative solution to Problem \ref{pr:kalton} was claimed in the recent preprint \cite{openai:26}. At the time of writing, I do not know if the solution has been verified by human beings, or if it has been put in a form that is (at least to me) more readable.
\end{remark}

We end this section by observing that if we drop the requirement that the complete separable space $M$ be p1u, then we can obtain a free space $\free{M}$ having the AP but failing the BAP quite straightforwardly, by taking advantage of some existing results.

\begin{example}
According to \cite[Theorem 1.e.7]{lindenstrauss:tzafriri:77}, there exists a separable Banach space $X$ with a Schauder basis (and hence the BAP) such that $X^*$ fails the AP. By \cite[Lemmas 1.e.18 and 1.e.19]{lindenstrauss:tzafriri:77}, for each $n \geq 1$, there exists an equivalent norm $\pndot{n}$ on $X$ such that $(X,\pndot{n})$ fails the $n$-BAP. On the other hand, $(X,\pndot{n})$ still has the BAP, so $\free{X,\pndot{n}}$ has the BAP by Theorem \ref{th:BAP}. Now let $M$ be the $\ell_1$-sum of the $(X,\pndot{n})$, $n\geq 1$, when considered as metric spaces (see \cite[Definition 1.13 (b)]{weaver:18}). That is,
\[
 M = \{0_M\} \cup (X\setminus\{0\} \times \omega\setminus\{0\}),
\]
with metric $d$ given by $d(0_M,(x,n))=d((x,n),0_M)=\pn{x}{n}$, $x \in X\setminus\{0\} \times \{n\}$, and 
\[
 d((x_1,n_1),(x_2,n_2)) = \pn{x_1}{n_1} + \pn{x_2}{n_2}, \quad x_1,x_2 \in X\setminus\{0\}. 
\]
By \cite[Proposition 3.9]{weaver:18}, $\free{M}$ is isometric to the Banach space $\ell_1$-sum of the $\free{X,\pndot{n}}$:
\[
 \free{M} \equiv \bigoplus_{\ell_1}\free{X,\pndot{n}}
\]
has the AP. However, it cannot have the BAP as it contains, for each $n\geq 1$, a $1$-complemented subspace failing the $n$-BAP.
\end{example}

\subsection{Free spaces as dual spaces}\label{subsec:dual}

Theorem \ref{th:fail_BAP_simple} also has something to say about dual spaces. The study of whether or not a free space is linearly isometric or isomorphic to a dual Banach space originates in work of Ciesielski and De Leeuw and was taken up later by Weaver (see \cite{weaver:99,weaver:18} and references therein), with investigations ongoing. Ideally one would like to find equivalent metric conditions on $M$ such that $\free{M} \cong X^*$ or $\free{M} \equiv X^*$ for some Banach space $X$. While asking for such conditions in full generality is a tall order, there have been some notable successes when one restricts one's attention to various subclasses of metric spaces.

\begin{theorem}[{\cite[Theorem 3.2]{aliaga:gartand:petitjean:prochazka:22}}]
Let $M$ be a proper metric space. Then the following are equivalent:
\begin{enumerate}[label={\upshape{(\roman*)}}]
 \item $M$ is p1u;
 \item $\free{M} \equiv X^*$ for some Banach space $X$;
 \item $\free{M} \cong X^*$ for some Banach space $X$.
\end{enumerate}
\end{theorem}

In contrast, if $M$ is complete and p1u but not proper, $\free{M}$ may fail to be isometric to a dual space. Recall that for any Banach space $X$, (the canonical image of) $X^*$ is $1$-complemented in $X^{***}$ via the restriction map $f \mapsto f\restrict{X}$, $f \in X^{***}$.

\begin{example}[{\cite[Example 5.8]{garcia-lirola:petitjean:prochazka:ruedazoca:18}}]
There is a countable uniformly discrete space $D$ such that $\free{D}$ is not $1$-complemented in $\free{D}^{**}$, thus $\free{D}\not\equiv X^*$ for any Banach space $X$.
\end{example}

Because the space $D$ above is also bounded, and since any two countably infinite bounded uniformly discrete spaces are Lipschitz isomorphic, $\free{D}$ is isomorphic to the dual space $\ell_1$ via Example \ref{ex:free} \ref{ex:spider} and the universal property. More examples of free spaces isomorphic to $\ell_1$ but not isometric to any dual space can be found in \cite{abrahamsen:lima:ostrak:27}.

To explain the assertion about dual spaces in Theorem \ref{th:fail_BAP_simple}, we state another well-known and remarkable result of Grothendieck.

\begin{theorem}[{Grothendieck \cite[Theorem 5.50]{ryan:02}}]
 Let the Banach space $X$ have the AP, RNP and be $1$-complemented in $X^{**}$. Then $X$ has the MAP.
\end{theorem}

In particular, if $X$ has the AP, is separable and isomorphic to $Y^*$ for some Banach space $Y$, then $Y^*$ has the AP, the RNP and is $1$-complemented in $Y^{***}$, so $Y^*$ has the MAP. It follows that $X$ has the BAP. Therefore, by Theorem \ref{th:discrete_AP}, the space $\free{D}$ in Theorem \ref{th:fail_BAP_simple}, which has the RNP, cannot be isomorphic to dual space. To the best of our knowledge, $\free{D}$ is the first example of this type.

\subsection{Descriptive set theory}

We follow the standard source for descriptive set theory \cite{kechris:95} and adopt the notation therein with some exceptions. The sets of natural numbers, countable ordinals and infinite sequences of natural numbers are denoted $\omega$, $\wone$ and $\omega^\omega$, respectively. We identify the power set of a set $\Gamma$ with $2^\Gamma$. A Polish space is a separable and completely metrisable topological space. With respect to the usual topology of pointwise convergence, products of countably many Polish spaces are Polish, as are $G_\delta$ subsets of Polish spaces.

We define the usual Borel hierarchy of a Polish space $X$ by transfinite recursion.

\begin{definition}[{\cite[p.~68]{kechris:95}}]\label{df:Borel_hierarchy}
We denote by $\SIG{0}{1}(X)$ the set of all open subsets of $X$. Assume that $\alpha < \wone$ is non-zero and that the additive family $\SIG{0}{\alpha}(X)$ of order $\alpha$ has been defined. We define the multiplicative family of order $\alpha$ by $\PI{0}{\alpha}(X)=\set{X\setminus A}{A \in \SIG{0}{\alpha}(X)}$. Assuming $\alpha \geq 2$ and the families $\PI{0}{\xi}(X)$ have been defined for all non-zero $\xi < \alpha$, we set
\[
 \SIG{0}{\alpha}(X) = \set{\bigcup_{n\in\omega} A_n}{A_n \in \bigcup_{1 \leq \xi < \alpha} \PI{0}{\xi}(X) \text{ for all }n\in\omega}.
\]
\end{definition}

Thus $\PI{0}{1}(X),\,\SIG{0}{2}(X),\,\PI{0}{2}(X),\,\SIG{0}{3}(X)$ are the families of closed, $F_\sigma$, $G_\delta$ and $G_{\delta\sigma}$ subsets of $X$, and so on. It is immediate that $\SIG{0}{\alpha}(X)$ and $\PI{0}{\alpha}(X)$ are closed under taking unions and intersections of countably many elements, respectively. We gather some of the basic properties of these families in a proposition that can be proved easily by transfinite induction.

\begin{proposition}[{\cite[p.~69 and Proposition 22.1]{kechris:95}}]\label{pr:Borel_hierarchy}
The families $\SIG{0}{\alpha}(X)$ have the following properties.
\begin{enumerate}[label={\upshape{(\roman*)}}]
 \item\label{pr:Borel_hierarchy_inc} $\SIG{0}{\alpha}(X) \subseteq \SIG{0}{\beta}(X)$ whenever $\alpha \leq \beta < \wone$;
 \item $\SIG{0}{\alpha}(X)$ is closed under taking unions or intersections of finitely many elements;
 \item\label{pr:Borel_hierarchy_cts} given a continuous map $\map{f}{W}{X}$ between Polish spaces, $f^{-1}(A) \in \SIG{0}{\alpha}(W)$ whenever $A\in\SIG{0}{\alpha}(X)$.
\end{enumerate}
Analogous statements apply to the families $\PI{0}{\alpha}(X)$.
\end{proposition}

Moreover, it is easy to see that
\[
\bigcup_{1 \leq \alpha < \wone} \SIG{0}{\alpha}(X) = \bigcup_{1 \leq \alpha < \wone} \PI{0}{\alpha}(X)
\]
is equal to the family of Borel subsets of $X$, which is denoted $\DEL{1}{1}(X)$. Thus the Borel hierarchy provides a way of organising the Borel subsets of a Polish space according to their complexity, which is measured using countable ordinals.

Whenever $A \in \SIG{0}{\alpha}(X)$, we say that $A$ is $\SIG{0}{\alpha}(X)$, or just $\SIG{0}{\alpha}$ if $X$ is clear from the context (as it usually will be); likewise for $\PI{0}{\alpha}(X)$. If $A$ is $\SIG{0}{\alpha}$ or $\PI{0}{\alpha}$ then we have an upper bound on the Borel complexity of $A$. Of course, if $A$ is e.g.~$\SIG{0}{\alpha}$ then it could be that $A$ is $\SIG{0}{\xi}$ for some $\xi < \alpha$, or $\PI{0}{\xi}$ for some $\xi \leq \alpha$. In order to bound the complexity of $A$ from below, we turn to the notions of reducibility and hardness.

Given subsets $B \subseteq W$, $A \subseteq X$ of Polish spaces $W$ and $X$, we say that $B$ is reducible to $A$ if there is a continuous function $\map{f}{W}{X}$ such that $B=f^{-1}(A)$. Let $\mathbf{\Gamma}(X)$ be a family of subsets of Polish space $X$ that is closed under taking continuous preimages, as is the case with $\SIG{0}{\alpha}(X)$ and $\PI{0}{\alpha}(X)$ by Proposition \ref{pr:Borel_hierarchy} \ref{pr:Borel_hierarchy_cts}.

\begin{definition}[{\cite[Definition 22.9]{kechris:95}}]\label{df:hardness_completeness}
A subset $A \subseteq X$ of a Polish space $X$ is called $\mathbf{\Gamma}$-hard if $B$ is reducible to $A$ whenever $B \in \mathbf{\Gamma}(W)$ and $W$ is Polish and zero-dimensional. If $A \in \mathbf{\Gamma}(X)$ as well then we call it $\mathbf{\Gamma}$-complete.
\end{definition}

According to \cite[Theorem 22.4]{kechris:95}, if $W$ is uncountable and Polish then there exists $B \in \SIG{0}{\alpha}(W)\setminus\PI{0}{\alpha}(W)$, whence $B$ is neither $\SIG{0}{\xi}$ for any $\xi < \alpha$, nor $\PI{0}{\xi}$ for any $\xi \leq \alpha$, by Proposition \ref{pr:Borel_hierarchy} \ref{pr:Borel_hierarchy_inc}. Therefore $\SIG{0}{\alpha}$-hard sets cannot be $\SIG{0}{\xi}$ for $\xi < \alpha$ or $\PI{0}{\xi}$ for $\xi \leq \alpha$, which means that hardness provides a way to bound complexity from below. If a set is moreover $\SIG{0}{\alpha}$-complete then its precise complexity has been found. Analogous statements hold for $\PI{0}{\alpha}$-hard and complete sets. Obviously, if a set is $\SIG{0}{\alpha}$-hard then its complement is $\PI{0}{\alpha}$-hard, and vice-versa; the same applies to completeness. The standard tactic for showing that $A$ is $\mathbf{\Gamma}$-hard, which we employ several times below, is to find a known $\mathbf{\Gamma}$-hard set that is reducible to $A$.

We ascend to the next rung of the complexity ladder.

\begin{definition}\label{dr:analytic}
Let $A$ be a subset of a Polish space $X$. We say that $A$ is analytic if there is another Polish space $W$, a set $B \in \DEL{1}{1}(W)$ and a continuous map $\map{f}{W}{X}$ such that $f(B)=A$. If $X\setminus A$ is analytic then $A$ is called coanalytic. The families of analytic and coanalytic subsets of $X$ are denoted $\SIG{1}{1}(X)$ and $\PI{1}{1}(X)$, respectively.
\end{definition}

Analytic and coanalytic sets have robust permanence properties. The families $\SIG{1}{1}(X)$ and $\PI{1}{1}(X)$ are closed under taking unions and intersections of countably many elements, and under taking images and preimages of continuous functions \cite[Proposition 14.4]{kechris:95}. The key exception to this is the act of taking complements.

It is obvious that $\DEL{1}{1}(X) \subseteq \SIG{1}{1}(X) \cap \PI{1}{1}(X)$; that equality holds is a fundamental result of Suslin.

\begin{theorem}[{Suslin \cite[Theorem 14.11]{kechris:95}}]\label{th:souslin}
We have $\DEL{1}{1}(X) = \SIG{1}{1}(X) \cap \PI{1}{1}(X)$.
\end{theorem}

According to another foundational result of Suslin, $\SIG{1}{1}(X)\setminus\DEL{1}{1}(X) \neq \varnothing$ whenever $X$ is an uncountable Polish space \cite[Theorem 14.2]{kechris:95}. In particular, $\SIG{1}{1}(X)$ and $\PI{1}{1}(X)$ are not closed under taking complements in general.

We move on to present some terminology and fundamental results about trees, which are a central concept in descriptive set theory. We denote by $\omega^{<\omega}$ the tree $\bigcup_{n\in\omega} \omega^n$ of all functions having domain some $n \in\omega$ and codomain $\omega$. This includes the empty function $\varnothing$. Given $s,t \in \omega^{<\omega}$, we write $s \preccurlyeq t$ when $t$ is an extension of $s$, i.e.~$s=t\restrict{|s|}$. This makes $(\omega^{<\omega},\preccurlyeq)$ into a poset. We write $s\perp t$ when $s,t$ are incomparable, and we let $s \wedge t$ denote the greatest element of $\omega^{<\omega}$ less than both $s$ and $t$ (so $(\omega^{<\omega},\preccurlyeq)$ is a meet-semilattice). Given $s,t \in \omega^{<\omega}$ and $n\in\omega$, we denote by $|s|:=\dom s$ the length of $s$ and write $s^\frown n$ to denote the sequence obtained by appending $n$ to the end of $s$, i.e.~$s^\frown n = s \cup \{(|s|,n)\}$.

\begin{definition}[]\label{df:trees}~
\begin{enumerate}[label={\upshape{(\roman*)}}]
\item A subset $T \subseteq \omega^{<\omega}$ is called a tree if it is downwards-closed, that is, $s \in T$ whenever $s \in \omega^{<\omega}$, $t \in T$ and $s \preccurlyeq t$.
\item The set $\Tr :=\set{T \in 2^{\omega^{<\omega}}}{T \text{ is a tree}}$, endowed with the topology of pointwise convergence, is called the space of trees.
\item A tree $T$ is called well-founded if it has no infinite totally ordered subset, and is called ill-founded otherwise.
\item The sets of ill-founded and well-founded trees in $\Tr$ are denoted $\IF$ and $\WF$, respectively.
\end{enumerate}
\end{definition}

It is easy to show that $\Tr$ is closed in $2^{\omega^{<\omega}}$ and hence a compact metric space (so Polish).  The sets $\IF$ and $\WF$ are canonical examples of $\SIG{1}{1}$-complete and $\PI{1}{1}$-complete sets.

\begin{theorem}[{Luzin, Sierpi\'nski \cite[Theorem 27.1]{kechris:95}}]\label{th:luzin_sierpinski}
The sets $\IF$ and $\WF$ are $\SIG{1}{1}$-complete and $\PI{1}{1}$-complete, respectively.
\end{theorem}

A standard way to show that a set is $\SIG{1}{1}$-hard is to show that $\IF$ is reducible to it; likewise for $\PI{1}{1}$-hardness.

\section{Polish codings}\label{sec:Polish_codings}

\subsection{Coding the class of complete infinite separable metric spaces}

In the next two sections we follow and expand on \cite[Section 2]{smith:27b}. We set up our descriptive set-theoretic framework of the study of the class of complete infinite separable metric spaces and the class of infinite-dimensional separable free spaces. The definition of the following space is essentially due to Vershik \cite{vershik:98,vershik:04}, though to account for finite metric spaces he defines his space more generally in terms of semimetrics or pseudo-metrics on $\omega$ (that is, functions $d \in [0,\infty)^{\omega\times\omega}$ that are metrics except that one can have $d(i,j)=0$ for distinct $i,j\in\omega$) instead of metrics.

\begin{definition}[{\cite[p.~923]{vershik:98}}]
Define
\[
\vs = \set{d \in [0,\infty)^{\omega\times\omega}}{\text{$d$ is a metric on $\omega$}}.
\]
\end{definition}

Given $d\in\vs$, we shall denote by $M_d$ the completion of $(\omega,d)$. Of course, this is a complete infinite separable metric space. The next result shows that, when endowed with the topology of pointwise convergence, $\vs$ is a Polish space and, given any complete infinite separable metric space $M$, there exists $d\in\vs$ such that $M_d \equiv M$.

\begin{proposition}[{\cite{vershik:98}}]\label{pr:vs_Polish}
The set $\vs$ is a $G_\delta$ subset of $[0,\infty)^{\omega\times\omega}$, hence it is Polish. Given a complete infinite separable metric space $M$, there exists $d \in \vs$ such that $M_d \equiv M$.
\end{proposition}

\begin{proof}
 Let $d \in [0,\infty)^{\omega\times\omega}$. Of course, $d\in\vs$ if and only if, for all $i,j,k\in\omega$:
\begin{enumerate}[label={\upshape{(\roman*)}}]
 \item\label{eq:positive} $d(i,i)=0$ and $d(i,j)>0$ whenever $i \neq j$;
 \item\label{eq:symmetric} $d(i,j)=d(j,i)$;
 \item\label{eq:triangle} $d(i,k) \leq d(i,j)+d(j,k)$.
\end{enumerate}

The set of all $d$ satisfying \ref{eq:symmetric} is closed in $[0,\infty)^{\omega\times\omega}$: if $d_n \to d$ and each $d_n$ satisfies \ref{eq:symmetric}, then $d(i,j) = \lim_n d_n(i,j) = \lim_n d_n(j,i) = d(j,i)$ for all $i,j \in \omega$, so $d$ satisfies \ref{eq:symmetric}. Likewise, the set of all $d$ satisfying \ref{eq:triangle} is closed. Finally, $d$ satisfies \ref{eq:positive} if and only if $d \in A \cap \bigcap_{i\neq j \in \omega} U_{i,j}$, where
\[
A := \set{d \in [0,\infty)^{\omega\times\omega}}{d(i,i)=0 \text{ for all }i \in \omega}
\]
is closed and each
\[
U_{i,j} := \set{d \in [0,\infty)^{\omega\times\omega}}{d(i,j)>0}, \quad i\neq j,
\]
is open. Therefore $\vs$ is the intersection of three closed sets and a $G_\delta$ set, so it is a $G_\delta$ set.

Finally, let $(M,\theta)$ be complete infinite and separable. Let $(x_i)_{i\in\omega}$ be a dense sequence of distinct points in $M$ and define $d \in \vs$ by $d(i,j)=\theta(x_i,x_j)$, $i,j \in \omega$. Then $i \mapsto x_i$ is an isometry between $(\omega,d)$ and a dense subset of $(M,\theta)$ which extends uniquely to an isometry between $M_d$ and $(M,\theta)$.
\end{proof}

The foregoing gives us a means of parameterising or `coding' the class of complete infinite separable metric spaces via the Polish space $\vs$. The metric space $M$ is complete infinite and separable if and only if there exists $d\in\vs$ such that $M \equiv M_d$. We shall call any such $d$ a code for $M$.

We can also use $\vs$ to code the class of infinite-dimensional separable free spaces. Recall from Section \ref{subsec:free} that $\free{M}$ is infinite-dimensional and separable if and only if $M$ is infinite and separable, and that $\free{M}$ is indistinguishable from the free space over the completion of $M$. To each $d \in \vs$ we associate the infinite-dimensional separable free space $\free{M_d} = \free{\omega,d}$, and every infinite-dimensional separable free space can be coded by some $d\in\vs$. Recall from Proposition \ref{pr:change_base_point} that the isometric structure of free spaces is invariant under a change of base point. Because of this we shall assume that the base point of $M_d$ is always $0$.

We should mention that it is also possible to code the class of (not necessarily infinite) complete separable metric spaces using the set of closed subsets of the Urysohn universal separable metric space $\ury$, equipped with what is known as the Effros Borel structure (see e.g.~\cite{gao:09,gao:kechris:03}). Effros Borel spaces are examples of standard Borel spaces, which are measurable spaces Borel isomorphic to $(X,\DEL{1}{1}(X))$ for some Polish space $X$ (see \cite[Sections 12.B and 12.C]{kechris:95}). In standard Borel spaces it is possible to distinguish $\DEL{1}{1}$ sets from $\SIG{1}{1}$ sets and $\PI{1}{1}$ sets, but because standard Borel spaces lack an underlying canonical Polish topology, the Borel hierarchy loses meaning and topological tools such as the Baire category theorem become inaccessible. For these reasons we shall work with the Polish space $\vs$.

\subsection{Coding the class of infinite-dimensional separable Banach spaces}

We stated in the Introduction that Bossard set up the first framework for the study of separable Banach spaces via descriptive set-theoretic methods, namely the (standard) Effros Borel space $\mathcal{SE}$ of all closed linear subspaces of $C(2^\omega)$. This was adopted by all researchers in the field for some time thereafter and is commonly denoted SB (we write $\se$ to mean something else -- see below). However, as is pointed out above, standard Borel spaces lack an underlying canonical Polish topology. Following a programme initiated in \cite{godefroy:saint-raymond:18}, the authors of \cite{cuth:doucha:kurka:22,cuth:dolezal:doucha:kurka:22a,cuth:dolezal:doucha:kurka:22b}  observed that it is possible to code the class of infinite-dimensional separable Banach spaces using an arguably canonical Polish space that they denote by $\prsb$. This is the framework that we will adopt; as the definition of $\prsb$ unfolds below the reader will see clearly the parallels and compatibility with $\vs$, something we exploit directly later in Proposition \ref{pr:reduction}.

Given a set $\Gamma$, recall the Banach space $c_{00}(\Gamma)$ defined by
\[
c_{00}(\Gamma)=\set{v \in \R^\Gamma}{v(\gamma)=0 \text{ for all but finitely many }\gamma\in\Gamma}.
\]
Given $\gamma \in \Gamma$, let $e_\gamma \in c_{00}$ denote the function that assigns $1$ to $\gamma$ and $0$ to everything else. Then $(e_\gamma)_{\gamma\in\Gamma}$ is the canonical basis of $c_{00}(\Gamma)$. We set $c_{00}=c_{00}(\omega)$ and define the countable $\Q$-vector space
\[
 V = \set{v \in c_{00}}{v(i) \in \Q \text{ for all }i\in\omega}.
\]
Then the product space $[0,\infty)^V$ is Polish.

\begin{definition}[{\cite[Definition 5]{cuth:doucha:kurka:22}}]\label{df:prsb}
Define
\[
\prsb = \set{\mu \in [0,\infty)^V}{\text{$\mu$ extends (uniquely) to a norm on $c_{00}$}}.
\]
\end{definition}

Given $\mu\in\prsb$, we shall refer to the unique extension of $\mu$ to $c_{00}$ by $\mu$ as well. We denote by $X_\mu$ the completion of $(V,\mu)$ (equivalently, the completion of $(c_{00},\mu)$). This is an infinite-dimensional separable Banach space. As above, if $X$ is an infinite-dimensional separable Banach space, we call $\mu \in \prsb$ a code for $X$ if $X_\mu \equiv X$. The next result is analogous to Proposition \ref{pr:vs_Polish}.

\begin{proposition}[{\cite[pp.~387--388]{cuth:doucha:kurka:22}}]
The set $\prsb$ is a $G_\delta$ subset of $[0,\infty)^V$, hence it is Polish. Given an infinite-dimensional separable Banach space $X$, there exists $\mu \in \prsb$ such that $X_\mu \equiv X$.
\end{proposition}

\begin{proof}
As a first step towards showing that $\prsb$ is a $G_\delta$ set, we define
\[
 \prsb_0 = \set{\mu \in [0,\infty)^V}{\mu \text{ is a norm on }V}.
\]
Clearly $\prsb \subseteq \prsb_0$. Arguing as in the proof of Proposition \ref{pr:vs_Polish}, $\prsb_0$ is a $G_\delta$ subset of $[0,\infty)^V$. If $\mu \in \prsb_0$ then $\mu$ extends (uniquely) to a seminorm on $c_{00}$, which we also denote by $\mu$. Thus $\prsb=\bigcap_{n\in\omega} U_n$, where
\[
 U_n:=\set{\mu \in \prsb_0}{\mu(v)>0 \text{ whenever $v \in c_{00}\setminus\{0\}$ and $v(p) = 0$ for all $p \geq n$}}.
\]
We verify that $\prsb_0\setminus U_n$ is closed in $\prsb_0$ for all $n\in\omega$. Fix $n\in\omega$ and suppose that $\mu_k \in \prsb_0\setminus U_n$, $k\in\omega$, converge to $\mu \in \prsb_0$. Define
\[
H=\set{v \in c_{00}}{|v(i)| \leq 1 \text{ for all }i < n\text{ and }v(p)=0\text{ for all }p \geq n}
\]
and endow it with a standard product metric. As $\mu_k \in \prsb_0$ and $\mu_k(e_i) \to \mu(e_i)$, $i<n$, we have $\sup_k \Lip(\mu_k\restrict{H}) < \infty$. Because $\mu_k(v) \to \mu(v)$ for all $v \in H \cap V$, it follows that $\mu_k\to\mu$ uniformly on $H$. As $\mu_k \notin U_n$, by rescaling if necessary, we can find $v_k \in H$ such that $\mu_k(v_k)=0$ and $\max\set{|v_k(i)|}{i<n}=1$ for all $k\in\omega$. By compactness of $H$ we can assume $v_k \to v \in H\setminus\{0\}$. By uniform convergence, $\mu(v)=0$, so $\mu \notin U_n$. It follows that $\prsb$ is a $G_\delta$ subset of $\prsb_0$ and hence of $[0,\infty)^V$ also.

Now let $(X,\ndot)$ be an infinite-dimensional separable Banach space. Let $(x_i)_{i\in\omega}$ be a sequence of linearly independent vectors in $X$ having dense span. Define $\mu \in \prsb$ by $\mu(v)=\n{\sum_{i \in \omega} v(i)x_i}$, $v \in V$. Then $v \mapsto \sum_{i \in \omega} v(i)x_i$ is a linear isometry between $(V,\mu)$ and a dense subset of $(X,\ndot)$, which extends uniquely to a linear isometry between $X_\mu$ and $(X,\ndot)$.
\end{proof}

We continue by setting up a natural connection between $\vs$ and $\prsb$ which will be used several times later on. 

\begin{proposition}[{\cite[Proposition 3.1]{smith:27b}}]\label{pr:reduction}
There is a continuous map $\map{\Xi}{\vs}{\prsb}$ such that $X_{\Xi(d)}\equiv \free{M_d}$, $d\in\vs$.
\end{proposition}

\begin{proof}
Let $d\in \vs$. Recall from Section \ref{subsec:free} that the sequence $(\delta(i+1))_{i\in\omega}$ is linearly independent and has dense span in $\free{M_d}$. Define $\Xi:\vs\to\prsb$ by
\[
\Xi(d)(v) = \n{\sum_{i\in\omega} v(i)\delta(i+1)}_{\free{M_d}}, \quad v \in V;
\]
we quickly conclude that $X_{\Xi(d)}\equiv\free{M_d}$.

It remains to show that $\Xi$ is continuous. Let $d \in \vs$,  $v_1,\ldots,v_k \in V$ and $\ep \in (0,1)$. To get continuity of $\Xi$, we find $N\in\omega$ and $\delta > 0$ such that
\[
|\Xi(d')(v_\ell) - \Xi(d)(v_\ell)| < \ep, \quad 1 \leq \ell \leq k,
\]
whenever $d' \in \vs$ satisfies $|d'(i,j)-d(i,j)|<\delta$ for all $i,j \leq N$. 

Pick $N \in \omega$ such that $v_\ell(i)=0$ whenever $1 \leq \ell \leq k$ and $i \geq N$, and set
\[
r = \min\set{d(i,j)}{i < j \leq N} > 0, \quad L = 1 + \max\set{\Xi(d)(v_\ell)}{1 \leq \ell \leq k},
\]
$\alpha=\ep/(L+1)$ and $\delta = \alpha r$.

Consider any $d' \in \vs$ such that $|d'(i,j)-d(i,j)|<\delta$ whenever $i,j \leq N$. Then
\begin{equation}\label{eqn:reduction}
(1-\alpha)d(i,j) \leq d(i,j)-\delta < d'(i,j) < d(i,j) + \delta \leq (1+\alpha)d(i,j), \quad i< j \leq N,
\end{equation}
Let $f \in B_{\Lip_0(M_{d'})}$. By \eqref{eqn:reduction}, $f\restrict{N+1}$ is $(1+\alpha)$-$d$-Lipschitz, where $N+1=\{0,1,2,\ldots,N\}$. By McShane's extension theorem, there is $g \in (1+\alpha)B_{\Lip_0(M_d)}$ such that $g\restrict{N+1}=f\restrict{N+1}$. Hence
\begin{align*}
\sum_{i\in\omega} v_\ell(i)f(i+1) = \sum_{i<N} v_\ell(i)f(i+1) &= \sum_{i<N} v_\ell(i)g(i+1)\\
&= \sum_{i\in\omega} v_\ell(i)g(i+1) \leq (1+\alpha)\Xi(d)(v_\ell), \quad 1 \leq \ell \leq k.
\end{align*}
As these inequalities hold for all such $f$, we obtain
\[
\Xi(d')(v_\ell) \leq (1+\alpha)\Xi(d)(v_\ell) < \Xi(d)(v_\ell) + \ep < L, \quad 1 \leq \ell \leq k.
\]

Now we swap $d$ and $d'$ and largely repeat the above. Given $f \in B_{\Lip_0(M_d)}$, by \eqref{eqn:reduction} and McShane's theorem, we can find $g \in (1-\alpha)^{-1}B_{\Lip_0(M_{d'})}$ such that such that $g\restrict{N+1}=f\restrict{N+1}$. It follows that
\[
\Xi(d)(v_\ell) \leq \frac{1}{1-\alpha}\Xi(d')(v_\ell) = \bigg(1+\frac{\ep}{L}\bigg)\Xi(d')(v_\ell) < \Xi(d')(v_\ell)+\ep, \quad 1 \leq \ell \leq k. \qedhere
\]
\end{proof}

We let $\se \subseteq \mathcal{SE}$ denote the space of infinite-dimensional closed linear subspaces of $C(2^\omega)$. This is a $\DEL{1}{1}$ subset of $\mathcal{SE}$ (see e.g.~\cite[p.~11]{dodos:10}), which means it is again a standard Borel space. This follows both from the general theory (e.g.~\cite[Corollary 13.4]{kechris:95}) and the next result, which establishes a direct link between $\se$ and the Polish space $\prsb$, and lends weight to the claim that $\prsb$ is the canonical Polish space for coding the class of infinite-dimensional separable Banach spaces. It means that all existing results about $\se$ pass unscathed to $\prsb$, a fact that we will exploit several times below.

\begin{theorem}[{\cite[Theorem 8]{cuth:doucha:kurka:22}}]\label{th:Borel_iso}
There is a Borel isomorphism $\map{\Theta}{\prsb}{\se}$ such that $X_\mu \equiv \Theta(\mu)$ for all $\mu \in \prsb$.
\end{theorem}

Our first application of Theorem \ref{th:Borel_iso} is as a contribution towards the proof of the first result below, which will be of no surprise to specialists.

\begin{lemma}[{cf.~\cite[Proposition 3.2]{smith:27b}}]\label{lm:anal_relations}
The following embedding relations are $\SIG{1}{1}$ subsets of $\prsb\times\prsb$ and $\vs\times\vs$, respectively.
\begin{enumerate}[label={\upshape{(\roman*)}}]
 \item\label{lm:anal_relations_B_embed} $E_\prsb:=\set{(\mu,\mu') \in \prsb\times\prsb}{X_\mu \embed{} X_{\mu'}}$;
 \item\label{lm:anal_relations_R_embed} $E_\vs:=\set{(d,d') \in \vs\times\vs}{M_d \embed{} M_{d'}}$.
\end{enumerate}
\end{lemma}

\begin{proof}
The proof of \ref{lm:anal_relations_B_embed} follows immediately from \cite[Theorem 2.3 (ii)]{bossard:02} and Theorem \ref{th:Borel_iso}. The proof of \ref{lm:anal_relations_R_embed} is very similar to that of \cite[Lemma 4]{clemens:12}. For completeness we sketch a proof.
Define the $\SIG{0}{2}$ set $H \subseteq \vs\times\vs \times \omega^{\omega\times\omega} $ of all $(d,d',\pi)$ such that
\begin{enumerate}[label={\upshape{(\alph*)}}]
\item\label{pi_Cauchy} $d'(\pi(i,k),\pi(i,\ell)) \leq 2^{-k}$, $i,k,\ell\in\omega$ and $k \leq \ell$;
\item\label{pi_Lipschitz} and, for some $m\in\omega$,
\[
2^{-m}d(i,j) - 2^{-k} \leq d'(\pi(i,k),\pi(j,k)) \leq 2^md(i,j) + 2^{-k},\quad i,j,k \in \omega.
\]
\end{enumerate}
We show that, given $d,d' \in \vs$, $M_d \embed{} M_{d'}$ if and only if $(d,d',\pi) \in H$ for some $\pi \in \omega^{\omega\times\omega}$. Hence $E_\vs$ is the projection of $H$ onto $\vs\times\vs$, meaning that it is $\SIG{1}{1}$.
Let $(d,d',\pi) \in H$. We shall regard $\pi$ as a map from $\omega$ to $\omega^{\omega}$ via the identification $\pi(i)(k) = \pi(i,k)$, $i,k\in\omega$. Condition \ref{pi_Cauchy} tells us that each $\pi(i)$ is a $d'$-Cauchy sequence and thus we can identify it with an element of $M_{d'}$. Condition \ref{pi_Lipschitz} implies that, with this identification in place, $\pi$ is a Lipschitz embedding from $(\omega,d)$ into $M_{d'}$, which can of course be extended to one from $M_d$. 
Conversely, let $\map{\pi}{M_d}{M_{d'}}$ be a Lipschitz embedding satisfying $\Lip(\pi),\Lip(\pi^{-1}) \leq 2^m$. By the density of $(\omega,d')$ in $M_{d'}$, for each $i,k\in\omega$ we can define $\pi(i,k)$ to be the least $n\in\omega$ such that $d'(n,\pi(i)) \leq 2^{-k-1}$. Then (with the redefined $\pi \in \omega^{\omega\times\omega}$) it is a routine exercise to check that $(d,d',\pi) \in H$.
%
\end{proof}

\subsection{The descriptive complexity of some classes of metric spaces}\label{subsec:complexity}

The descriptive complexity of a few classes of complete separable metric spaces was established in \cite[Section 3]{smith:27b}. The purpose of this section is to expand on those results. We define several subsets of $\vs$ corresponding to classes of metric spaces that are well-known in general or have attracted the attention of researchers in free spaces, and establish their precise descriptive complexity. To get us started, we begin with a very easy example.

\begin{proposition}\label{pr:unbounded}
The set $\vsub:=\set{d \in \vs}{M_d \text{ is unbounded}}$ is a dense $G_\delta$.
\end{proposition}

\begin{proof}
Evidently $\vsub=\bigcap_{n\in\omega}\set{d\in\vs}{d(i,j)>n \text{ for some }i,j\in\omega}$, so it is a $G_\delta$. To demonstrate density, fix $d\in\vs$ and consider $d_n\in\vsub$, $n\in\omega$, defined by
\[
d_n(i,j) = \begin{cases}
           d(i,j) & \text{if }i,j < n\\
           j+1-n + d(0,i) & \text{if }i < n \leq j\\
           i+1-n + d(0,j) & \text{if }j < n \leq i\\
           |i-j| & \text{if }n \leq i,j.
          \end{cases}
\]
Clearly $d_n \to d$.
\end{proof}

Showing that our next example is also a dense $G_\delta$ in $\vs$ requires a non-trivial application of the Baire category theorem. We say that a complete separable metric space $(M,\theta)$ has the Urysohn universal property (UUP) if, given a finite metric space $(F,d)$, $x \in F$ and an isometric embedding $\map{\phi}{F\setminus\{x\}}{M}$, there is an isometric extension $\map{\psi}{F}{M}$ of $\phi$. There exists a complete separable space $\mathbb{U}$ with the UUP, and any complete separable metric space $M$ with the UUP is isometric to $\mathbb{U}$ \cite{heinonen:03,urysohn:27}.

\begin{theorem}[{\cite[Theorems 1 and 3]{vershik:04}}]\label{th:uup}
The set $\vsuup:=\set{d \in \vs}{M_d \text{ has the UUP}}$ is a dense $G_\delta$.
\end{theorem}

For this reason $\ury$ can be thought of as the generic complete separable metric space. In the same vein, the Holmes space $\free{\ury}$ (as it is called in \cite{fonf:wojtaszczyk:08}) can be considered the generic separable free space. All of our remaining examples are subsets of $\vs\setminus\vsuup$.

Recall that $(M,d)$ is an ultrametric space if $d$ satisfies the following strengthening of the triangle inequality:~$d(x,z) \leq \max\{d(x,y),d(y,z)\}$ whenever $x,y,z \in M$. If $M$ is a separable ultrametric space then $\free{M}\cong\ell_1$ and has a monotone Schauder basis \cite[Theorems 1 and 2]{cuth:doucha:16}. A metric characterisation of when a free space over a separable ultrametric space is isometric to a dual space was given recently in \cite[Main theorem]{abrahamsen:lima:ostrak:27}. The authors prove that, given a complete separable metric space $M$, $\free{M} \equiv X^*$ for some $X$ if and only if $\free{M}$ is $1$-complemented in $\free{M}^{**}$, which in turn is equivalent to $M$ being spherically complete:~every nested sequence of balls in $M$ has non-empty intersection.

More generally, $(M,d)$ is known as a $0$-hyperbolic metric space if $d$ satisfies the $4$-point property:
\[
 d(u,v)+d(x,y) \leq \max\{d(u,x)+d(v,y),d(u,y)+d(v,x)\}, \quad u,v,x,y \in M.
\]
It is known that $M$ is $0$-hyperbolic if and only if it embeds isometrically into an $\R$-tree \cite[Section 3]{evans:08}. Godard proved that a separable metric space $M$ is $0$-hyperbolic if and only if $\free{M} \embed{1} L_1$ \cite[Theorem 4.2 and p.~4317]{godard:10}.

Given that $d$ is an ultrametric if and only if it is so on a dense subset of $M$, and likewise for $d$ satisfying the $4$-point property, the subsets
\begin{align*}
\vs_{\mathrm{ult}} &:=\set{d \in \vs}{M_d \text{ is an ultrametric space}}\\
\text{and}\quad\vs_{\mathrm{0hyp}} &:=\set{d \in \vs}{M_d \text{ is $0$-hyperbolic}}
\end{align*}
are closed in $\vs$.

The classes of uniformly discrete metric spaces and H\"older or snowflake metric spaces have received much attention by free space researchers (to get started see \cite{kalton:04,weaver:99,weaver:18}). We say that $d$ is a H\"older or snowflake metric if $d^\alpha$ is again a metric for some $\alpha > 1$. Given a fixed strictly decreasing sequence $(\alpha_m)_{m\in\omega}$ of real numbers tending to $1$, $d$ is a snowflake metric if and only if $d^{\alpha_m}$ is a metric for some $m\in\omega$.

\begin{proposition}
The sets
\begin{align*}
\vsud &:=\set{d \in \vs}{M_d \text{ is uniformly discrete}}\\
\text{and}\quad\vs_{\mathrm{sno}}&:=\set{d \in \vs}{M_d \text{ is a snowflake space}}
\end{align*}
are $\SIG{0}{2}$, i.e.~$F_\sigma$ sets.
\end{proposition}

\begin{proof}
Evidently,
\begin{align*}
\vsud &= \bigcup_{m\in\omega}\set{d\in\vs}{d(i,j) \geq 2^{-m} \text{ for all }i,j \in\omega}\\
\text{and}\quad \vs_{\mathrm{sno}} &= \bigcup_{m\in\omega} \set{d\in\vs}{d(i,k)^{\alpha_m} \leq d(i,j)^{\alpha_m}+d(j,k)^{\alpha_m} \text{ for all }i,j,k \in\omega}. \qedhere
\end{align*}
\end{proof}

As $\vsud$ and $\vs_{\mathrm{sno}}$ are easily seen to be dense in $\vs$ (for $\vsud$ consider Proposition \ref{pr:unbounded}), neither can be $\PI{0}{2}$, i.e.~$G_\delta$ sets, by Theorem \ref{th:uup} and the Baire category theorem.

It should come as no surprise that the class of compact metric spaces features widely in the free space literature. Define $\vsc=\set{d \in \vs}{M_d \text{ is compact}}$. It is stated without proof in \cite[Remark 3.6]{smith:27b} that this set is $\PI{0}{3}$; we include a proof of this fact here.

\begin{proposition}[{cf.~\cite[Remark 3.6]{smith:27b}}]\label{pr:vsc_upper}
The set $\vsc$ is $\PI{0}{3}$.
\end{proposition}

\begin{proof}
Given $d \in \vs$, $M_d$ is compact if and only if $(\omega,d)$ is totally bounded, so
\[
 \vsc = \bigcap_{m \in \omega}\bigcup_{\substack{F \subseteq \omega \\ \text{finite}}}\bigcap_{i\in\omega}\bigcup_{j\in F}\set{d \in \vs}{d(i,j) \leq 2^{-m}},
\]
which is $\PI{0}{3}$. 
\end{proof}

The class of proper metric spaces also features extensively in free space literature, going back to Weaver who (along with others) calls them boundedly compact metric spaces. Define $\vspro=\set{d \in \vs}{M_d \text{ is proper}}$.

\begin{proposition}\label{pr:proper_upper}
The set $\vspro$ is also $\PI{0}{3}$.
\end{proposition}

\begin{proof}
Clearly $d \in \vspro$ if and only if $\set{i \in \omega}{d(0,i) < 2^m}$ is $d$-totally bounded for all $m\in\omega$. Hence
\[
 \vspro = \bigcap_{m\in\omega}\bigcup_{\substack{F \subseteq \omega \\ \text{finite}}} \bigcap_{i\in\omega}\bigcup_{j\in F}\set{d \in \vs}{d(0,i) \geq 2^m \text{ or }d(i,j)\leq 2^{-m}},
\]
which as above is $\PI{0}{3}$.
\end{proof}

The last two results provided a common upper bound on the complexity of $\vsc$ and $\vspro$. To determine the exact complexity of these sets we need a common lower bound, obtained via hardness, and for this we exploit a tool for generating continuous maps from power sets to $\vs$.

\begin{lemma}[{\cite[Lemma 3.5]{smith:27b}}]\label{lm:continuous_metric}
Let $(M,d)$ be a metric space, $A \subseteq \omega$, $\map{\phi_0}{A}{M}$ and $\map{\phi_1,\phi_2}{\omega\setminus A}{M}$ injections with pairwise disjoint ranges, and let $\map{\tau}{\omega\setminus A}{\Gamma}$, where $\Gamma$ is a set. Then the map $\map{\Psi}{2^\Gamma}{M^\omega}$ given by
\[
\Psi(E)(n) = \begin{cases} \phi_0(n) & \text{if }n \in A,\\
\phi_1(n) & \text{if }n \in \omega\setminus A \text{ and }\tau(n) \notin E,\\
\phi_2(n) & \text{if }n \in \omega\setminus A \text{ and }\tau(n) \in E, \end{cases} \quad E \in 2^\Gamma,
\]
is continuous. Moreover, the map $\map{\Delta}{2^\Gamma}{[0,\infty)^{\omega\times\omega}}$ given by
\[
\Delta(E)(m,n)=d(\Psi(E)(m),\Psi(E)(n)), \quad m,n \in \omega,
\]
is continuous and takes values in $\vs$. Finally, $(\omega,\Delta(E))$ is isometric to $(\Psi(E)(\omega),d)$.
\end{lemma}

It turns out that the argument used in \cite[Remark 3.6]{smith:27b} to show that $\vsc$ is $\PI{0}{3}$-hard also works for $\vspro$.

\begin{proposition}[{cf.~\cite[Remark 3.6]{smith:27b}}]
The sets $\vsc$ and $\vspro$ are $\PI{0}{3}$-complete.
\end{proposition}

\begin{proof}
Given Propositions \ref{pr:vsc_upper} and \ref{pr:proper_upper}, it suffices to show that these sets are $\PI{0}{3}$-hard. Let
\[
P = \set{E \in 2^{\omega\times\omega}}{\set{j \in \omega}{(i,j) \in E} \text{ is finite for all }i \in \omega}.
\]
By \cite[Exercise 23.1]{kechris:95}, $P$ is $\PI{0}{3}$-complete. Now set $\Gamma=\omega\times\omega$, $M=\ell_1(\Gamma \cup \{\infty\})$, $A=\{0\}$ and $\phi_0=\{(0,0)\}$. Let $d$ be the metric on $M$ inherited from the canonical norm, let $\map{\tau}{\omega\setminus A}{\Gamma}$ be a bijection, let $(e_\gamma)_{\gamma \in \Gamma\cup\{\infty\}}$ be the usual basis of $M$, and define injections $\map{\phi_1,\phi_2}{\omega\setminus A}{M}$ by
\[
\phi_1(n) = 2^{-n}e_\infty \quad\text{and}\quad \phi_2(n) = 2^{-p(\tau(n))}e_{\tau(n)},
\]
where $\map{p}{\omega\times\omega}{\omega}$ is the projection onto the first coordinate. It is clear to see that the ranges of $\phi_0,\phi_1,\phi_2$ are pairwise disjoint. Let $\Delta$ be the map furnished by Lemma \ref{lm:continuous_metric}. Then it is easy to check that $M_{\Delta(E)} = (\omega,\Delta(E))$ and is bounded for all $E$, and that $M_{\Delta(E)}$ is compact, equivalently proper, if and only if $E \in P$. Therefore $P=\Delta^{-1}(\vsc)=\Delta^{-1}(\vspro)$, which implies $\vsc$ and $\vspro$ are $\PI{0}{3}$-hard.
\end{proof}

Now we turn to the classes of complete discrete and p1u metric spaces. Define
\[
\vsd = \set{d \in \vs}{M_d \text{ is discrete}} \quad\text{and}\quad \vspu = \set{d \in \vs}{M_d \text{ is p1u}}.
\]

\begin{proposition}[{\cite[Proposition 3.3]{smith:27b}}]\label{pr:coanalytic}
The set $\vsd$ is $\PI{1}{1}$.
\end{proposition}

\begin{proof}
We show that $\vs\setminus\vsd$ is $\SIG{1}{1}$. It is clear that $d \in \vsd$ if and only if every Cauchy sequence in $(\omega,d)$ is eventually constant. Given $k,m \in \omega$, define the sets
\[
 A_{k,m} = \set{(d,x) \in \vs \times \omega^\omega}{d(x(i),x(j)) \leq 2^{-k} \text{ for all }i,j \geq m},
\]
and
\[
 B_m = \set{x \in \omega^\omega}{x(i)=x(m) \text{ whenever }i \geq m},
\]
which are closed in $\vs \times \omega^\omega$ and $\omega^\omega$, respectively. Then $(d,x) \in A:=\bigcap_{k \in \omega}\bigcup_{m\in \omega} A_{k,m}$ if and only if $x \in \omega^\omega$ is Cauchy in $(\omega,d)$, and $x \in B:=\bigcup_{m\in\omega} B_m$ if and only if $x$ is eventually constant. Therefore $\vs\setminus\vsd$ is $\SIG{1}{1}$ because it is the image of $A\setminus (\vs\times B) \subseteq \vs\times\omega^\omega$ under the projection onto the first coordinate.
\end{proof}

\begin{proposition}[{\cite[Proposition 3.4]{smith:27b}}]\label{pr:p1u_coanalytic}
The set $\vspu$ is $\PI{1}{1}$.
\end{proposition}

\begin{proof}
By Theorem \ref{th:Borel_iso} and \cite[Corollary 3.3]{bossard:02},
\[
\prsb_{\textrm{RNP}}:=\set{\mu \in \prsb}{X_\mu \text{ has the RNP}}
\]
is $\PI{1}{1}$. By Proposition \ref{pr:reduction} and \cite[Theorem 4.6]{aliaga:gartand:petitjean:prochazka:22}, $\vspu = \Xi^{-1}(\prsb_{\textrm{RNP}})$ is $\PI{1}{1}$.
\end{proof}

The proof above is brief but indirect in the sense that it relies heavily on Banach space theory. It is claimed on \cite[p.~8]{smith:27b} that a more direct (albeit longer) proof can be found using the characterisation of p1u spaces as those that admit no curve fragments. Such a proof is given in \cite{tan:27}. We see later in Proposition \ref{pr:vsd_vspu_complete} that $\vsd$ and $\vspu$ are $\PI{1}{1}$-complete.

For the proof of Theorem \ref{th:unif_loc_compact}, it will help to know the descriptive complexity of the class of uniformly locally compact spaces relative to $\vs$. Define
\[
\vsulc=\set{d\in\vs}{M_d \text{ is uniformly locally compact}}.
\]

\begin{proposition}\label{pr:unif_loc_cpt}
The set $\vsulc$ is $\SIG{0}{4}$.
\end{proposition}

\begin{proof}
Given $s,j,k,\ell \in \omega$ and finite $F\subseteq \omega$, define the closed set
\[
A_{s,j,k,F,\ell} = \set{d \in \vs}{d(\ell,j) \geq 2^{-s} \text{ or }d(\ell,m) \leq 2^{-k}\text{ for some }m \in F}.
\]
We claim that
\[
\vsulc = \bigcup_{s\in\omega}\bigcap_{j,k\in\omega}\bigcup_{F\subseteq \omega\,\text{finite}}\bigcap_{\ell\in\omega} A_{s,j,k,F,\ell}.
\]
Let $d$ belong to the set on the right hand side above. Then there exists $s \in \omega$ such that, whenever $j\in \omega$, the set $B:=\set{\ell \in \omega}{d(\ell,j) < 2^{-s}}$ is totally bounded. Indeed, given $k\in\omega$, there is a finite set $F\subseteq \omega$ such that if $d(\ell,j) < 2^{-s}$, then $d(\ell,m) \leq 2^{-k}$ for some $m\in F$. Now consider $r \in (0,2^{-s})$ and $\cl{B}(j,r)$, which is the closure of the ball $B(j,r)$ in $M_d$. As $\cl{B}(j,r) \cap \omega \subseteq B$, we see that $\cl{B}(j,r)$ is totally bounded and hence compact. As $\omega$ is dense in $M_d$, it follows that $\cl{B}(x,r)$ is compact whenever $x\in M_d$ and $r \in (0,2^{-s})$. Hence $d \in \vsulc$. It should be clear from the above argument that the reverse inclusion holds as well. Therefore $\vsulc$ is $\SIG{0}{4}$.
\end{proof}

With a more involved application of Lemma \ref{lm:continuous_metric}, we can show that the complexity calculation above is exact.

\begin{proposition}\label{pr:vsulc_hardness}
The sets $\vsulc$ and $\vsulc \cap \vspu$ are $\SIG{0}{4}$-hard. In particular, $\vsulc$ is $\SIG{0}{4}$-complete.
\end{proposition}

\begin{proof}
Given $E \in 2^{\omega\times\omega}$, define
\[
 R(E) = \set{m\in\omega}{(\{m\}\times\omega) \cap E \text{ is infinite}}.
\]

According to \cite[Exercise 23.6]{kechris:95}, the set
 \[
  P := \set{E \in 2^{\omega\times\omega}}{R(E)\text{ is infinite}}
 \]
is $\PI{0}{4}$-complete. Therefore
\[
Q:= 2^{\omega\times\omega}\setminus P = \set{E \in 2^{\omega\times\omega}}{R(E)\text{ is finite}}
\]
is $\SIG{0}{4}$-complete.

Now set $\Gamma=\omega\times\omega$, $M=\ell_1(\Gamma\cup\{\infty\})$, $A=\{0\}$ and $\phi_0=\{(0,1)\}$. Let $d$ be the metric on $M$ inherited from the canonical norm $\pndot{1}$, let $\map{\tau}{\omega\setminus A}{\Gamma}$ be a bijection, let $(e_\gamma)_{\gamma \in \Gamma\cup\{\infty\}}$ be the usual basis of $M$, and define injections $\map{\phi_1,\phi_2}{\omega\setminus A}{M}$ by
\[
\phi_1(k) = 2^{-k}e_\infty \quad\text{and}\quad \phi_2(k) = 2^{-p(\tau(k))}e_{\tau(k)},
\]
where $\map{p}{\omega\times\omega}{\omega}$ is the projection onto the first coordinate. Evidently the ranges of $\phi_0,\phi_1,\phi_2$ are pairwise disjoint. Let $\Psi$ and $\Delta$ be the maps furnished by \cite[Lemma 3.5]{smith:27b}. 

Given $m\in\omega$, define $J_{E,m} = \set{k\in\omega}{\pn{\Psi(E)(k)}{1} = 2^{-m}}$. We have $k\in J_{E,m}$ if and only if either $\tau(k) \notin E$ and $k=m$, or $\tau(k) \in E$ and $p(\tau(k))=m$. It is clear to see that if $k \in J_{E,m}$ then $\Delta(E)(k,\ell) = d(\Psi(E)(k),\Psi(E)(\ell)) \geq 2^{-m-1}$ whenever $\ell \neq k$. Therefore $J_{E,m} \subseteq (\omega,\Delta(E))$ is uniformly discrete for every $m\in\omega$, and $0$ is the only possible accumulation point of $(\omega,\Delta(E))$. In particular, $(\omega,\Delta(E))=M_{\Delta(E)}$ is complete, and $\Delta(E) \in \vspu$ for all $E$. Furthermore, we have
\[
 \tau^{-1}((\{m\}\times\omega) \cap E) \subseteq J_{E,m} \subseteq \tau^{-1}((\{m\}\times\omega) \cap E) \cup \{m\}.
\]
In particular, $J_{E,m}$ is infinite if and only if $(\{m\}\times\omega) \cap E$ is infinite.

If $E \in P$ then $M_{\Delta(T)}$ fails to be locally compact because $\cl{B}(0,r)$ is not compact for any $r>0$. Indeed, given $r>0$, as $R(E)$ is infinite we can pick $m\in\omega$ such that $2^{-m} < r$ and $(\{m\}\times\omega) \cap E$ is infinite. Thus $B(0,r)$ includes the infinite uniformly discrete subset $J_{E,m}$.

If $E \in Q$ then there exists $m_0\in\omega$ such that $(\{m\}\times\omega) \cap E)$, and hence $J_{E,m}$, is finite whenever $m \geq m_0$. Set $r = 2^{-m_0-2}$. We show that $\cl{B}(k,r)$ is compact for all $k\in\omega$. Indeed, let $k \in J_{E,m}$. If $m\leq m_0$ then $\cl{B}(k,r) \subseteq B(k,2^{-m-1})$ is a singleton. If $m > m_0$ then
\[
 B(k,r) \subseteq \{0\} \cup \bigcup_{p>m_0} J_{E,p}.
\]
The set on the right hand side above is compact because each $J_{E,p}$ is finite and its only possible accumulation point is $0$. Hence $\cl{B}(k,r)$ is compact. For the same reason $\cl{B}(0,r)$ is compact.

We conclude that $\Delta^{-1}(\vsulc) = \Delta^{-1}(\vsulc \cap \vspu) = Q$, hence $\vsulc$ and $\vsulc \cap \vspu$ are $\SIG{0}{4}$-hard. The second statement follows after combining this with Proposition \ref{pr:unif_loc_cpt}.
\end{proof}

Later, in Theorem \ref{th:pp1u}, we show that $\vsulc \cap \vspu$ is $\SIG{0}{4}$, so this set is $\SIG{0}{4}$-complete as well.

\section{Main results}\label{sec:main_results}

\subsection{Supporting results}

In this subsection, we mainly follow part of \cite[Section 3]{smith:27b}. We fix a metric $\rho$ on $\omega^{<\omega}$ as follows. Let $(e_s)_{s\in \omega^{<\omega}}$ denote the usual basis of $c_{00}(\omega^{<\omega})$ and define the injection $\map{\Omega}{\omega^{<\omega}}{c_{00}(\omega^{<\omega})}$ by
\[
 \Omega(s) = \sum_{r \preccurlyeq s} 2^{-|r|}e_r, \quad s \in \omega^{<\omega}.
\]
Then define $\rho(s,t)=\pn{\Omega(s)-\Omega(t)}{\infty}$, $s,t \in \omega^{<\omega}$. If $s \perp t$ then $s \wedge t \prec s,t$ and
\begin{equation}\label{eqn:metric_calc}
 \rho(s,t) = \pn{\sum_{s \wedge t \prec r \preccurlyeq s} 2^{-|r|}e_r - \sum_{s \wedge t \prec r \preccurlyeq t} 2^{-|r|}e_r}{\infty} = 2^{-|s \wedge t|-1},
\end{equation}
and we get the same expression for $\rho(s,t)$ if $s$ and $t$ are distinct and comparable. In particular, $(q\restrict{n})_{n\in\omega}$ is $\rho$-Cauchy whenever $q \in \omega^\omega$.

Let $(M,\theta)$ be complete infinite and separable, and fix a dense sequence $(x_i)_{i\in\omega}$ in $M$ whose elements repeat infinitely often. Define another metric $\eta$ on $\omega^{<\omega}$ by
\[
 \eta(s,t) = \rho(s,t)+\theta(x_{|s|},x_{|t|}), \quad s,t \in \omega^{<\omega}.
\]

\begin{lemma}[{\cite[Lemma 3.8]{smith:27b}}]\label{lm:discrete_complete}
The space $(\omega^{<\omega},\eta)$ is discrete, and $(T,\eta)$ is complete whenever $T \in \mathbf{WF}$.
\end{lemma}

\begin{proof}
Fix $s \in \omega^{<\omega}$. Given $t \in \omega^{<\omega}\setminus\{s\}$, by \eqref{eqn:metric_calc}
\[
 \eta(s,t) \geq \rho(s,t) = 2^{-|s \wedge t|-1} \geq 2^{-|s|-1}.
\]
Hence $\eta(s,t) \geq 2^{-|s|-1}$ whenever $t \in \omega^{<\omega}\setminus\{s\}$, meaning that $\eta$ is discrete.

Now let $T \in \mathbf{WF}$ and let $(s_n) \subseteq T$ be $\eta$-Cauchy. We find a strictly increasing finite sequence $r_0 \prec r_1 \prec r_2 \prec \ldots$ of elements of $T$ and infinite subsets $L_0 \supseteq L_1 \supseteq L_2 \supseteq \ldots$ of $\omega$ such that $r_k \preccurlyeq s_n$ for all $n \in L_k$. Begin by setting $r_0 = \varnothing$ and $L_0=\omega$. Given $r_k$ and $L_k$, either there exists $m \in \omega$ and an infinite subset $L_{k+1} \subseteq L_k$ such that $r_k^\frown m \preccurlyeq s_n$ for all $n \in L_{k+1}$, or not. If the first case holds, set $r_{k+1} = r_k^\frown m$ and continue the process, else terminate it (note $r_{k+1} \in T$ as $T$ is downwards closed). Because $T \in \mathbf{WF}$, this process must terminate at some finite stage $k$. By construction we know that $L_k$ is infinite and $r_k \preccurlyeq s_n$ for all $n \in L_k$ but also, given $m \in \omega$, the set $H_m:=\set{n \in L_k}{r_k^\frown m \preccurlyeq s_n}$ must be finite. If $n_1 \in H_{m_1}$ and $n_2 \in H_{m_2}$ for distinct $m_1,m_2 \in \omega$, then $s_{n_1} \perp s_{n_2}$ and $s_{n_1} \wedge s_{n_2} = r_k$, giving
\[
 \eta(s_{n_1},s_{n_2}) \geq \rho(s_{n_1},s_{n_2}) = 2^{-|r_k|-1}.
\]
Because $(s_n)$ is $\eta$-Cauchy, it follows that $H_m$ is empty for all but finitely many $m \in \omega$, and thus $s_n = r_k$ for infinitely many $n \in L_k$. Again because $(s_n)$ is $\eta$-Cauchy, we conclude that it must converge to $r_k$. This proves that $(T,\eta)$ is complete.
\end{proof}

For the next two lemmas, we write $\cl{M}$ to mean the completion of the metric space $M$.

\begin{lemma}[{\cite[Lemma 3.7]{smith:27b}}]\label{lm:containing_M}
We have $M\embed{1,r}\cl{(T,\eta)}$ whenever $T \in \IF$.
\end{lemma}

\begin{proof}
Let $T\in\IF$ and let $q \in \omega^{\omega}$ such that $B:=\set{q\restrict{n}}{n \in \omega} \subseteq T$. We define an isometric embedding $\map{\phi}{M}{\cl{(B,\eta)}}$ as follows. Given $x \in M$, because the elements of $(x_i)$ repeat infinitely often, there exist $i_0 < i_1 < i_2 < \ldots$ such that $\theta(x_{i_k},x)\to 0$. Given that $(q\restrict{i})$ is $\rho$-Cauchy, $(q\restrict{i_k})$ is $\eta$-Cauchy. Let $\phi(x) = \lim_k q\restrict{i_k} \in \cl{(B,\eta)}$. This is well-defined because if $j_0 < j_1 < j_2 < \ldots$ also satisfy $\theta(x_{j_k},x)\to 0$ then $\eta(q\restrict{i_k},q\restrict{j_k}) = \rho(q\restrict{i_k},q\restrict{j_k})+\theta(x_{i_k},x_{j_k}) \to 0$, again as $(q\restrict{i})$ is $\rho$-Cauchy. Next, we check that $\map{\phi}{M}{\cl{(B,\eta)}\subseteq \cl{(T,\eta)}}$ is an isometric embedding. With $x$ and the $i_k$ as above, let $y \in M$ and this time let $j_0 < j_1 < j_2 < \ldots$ such that $\theta(y,x_{j_k})\to 0$. Then once more as $(q\restrict{i})$ is $\rho$-Cauchy,
\[
 \eta(\phi(x),\phi(y)) = \lim_k \eta(q\restrict{i_k},q\restrict{j_k}) = \lim_k \rho(q\restrict{i_k},q\restrict{j_k})+\theta(x_{i_k},x_{j_k}) = \theta(x,y).
\]
Define $\map{\zeta}{(T,\eta)}{(M,\theta)}$ by $\zeta(s)=x_{|s|}$. This map is $1$-Lipschitz because $\theta(\zeta(s),\zeta(t)) = \theta(x_{|s|},x_{|t|}) \leq \eta(s,t)$, $s,t \in T$. Let $\map{r}{\cl{(T,\eta)}}{\phi(M) \subseteq \cl{(B,\eta)}}$ be the $1$-Lipschitz extension of $\phi \circ \zeta$ to $\cl{(T,\eta)}$ ($\phi(M)$ is complete as $M$ is complete). Moreover $r(\phi(x))=\phi(x)$ whenever $x \in M$. Indeed, given $i_0 < i_1 < i_2 < \ldots$ such that $\theta(x_{i_k},x)\to 0$, we have $\phi(x)=\lim_k q\restrict{i_k}$, so $r(\phi(x)) = \lim_k\phi(\zeta(q\restrict{i_k}))=\lim_k \phi(x_{i_k})=\phi(x)$.
\end{proof}

The next result is proved using Lemmas \ref{lm:discrete_complete} and \ref{lm:containing_M}.

\begin{lemma}[{\cite[Lemma 3.9]{smith:27b}}]\label{lm:key}
Let $M$ be a complete separable metric space. There is a continuous map $\map{\Delta}{\Tr}{\vs}$ such that $\Delta(T)\in\vsd$ whenever $T \in \WF$, and $M \embed{1,r} M_{\Delta(T)}$ whenever $T \in \IF$.
\end{lemma}

\begin{proof} Let $(\omega^{<\omega},\eta)$ be the metric space obtained above applied to $M$. Let $W=\omega^{<\omega} \cup (\omega^{<\omega} \times \{0\})$. We extend $\eta$ to a metric on $W$, again labelled $\eta$, by setting for $x \neq y$
 \[
  \eta(x,y) = \begin{cases} 1 & \text{if }x,y \notin \omega^{<\omega},\, x \neq y,\\
  1+\eta(\varnothing,x) & \text{if }x \in \omega^{<\omega},\, y \notin \omega^{<\omega},\\
  1+\eta(\varnothing,y) & \text{if }x \notin \omega^{<\omega},\, y \in \omega^{<\omega}.
  \end{cases}
 \]
It is routine to verify that this extension satisfies the triangle inequality.

Set $A=\phi_0=\varnothing$, $\Gamma=\omega^{<\omega}$, let $\map{\tau}{\omega}{\Gamma}$ be a bijection, and define injections $\map{\phi_1,\phi_2}{\omega}{W}$ by $\phi_1(n)=(\tau(n),0)$ and $\phi_2(n)=\tau(n)$, $n\in\omega$. Let $\Psi$ and $\Delta$ be the continuous maps furnished by Lemma \ref{lm:continuous_metric} applied to $W$, which we then restrict to $\Tr$. We observe that $\Psi(T)(\omega) = T \cup ((\omega^{<\omega}\setminus T) \times \{0\})$ for all $T \in \Tr$.

Let $T\in\WF$. Using Lemma \ref{lm:discrete_complete}, $(T,\eta)$ is discrete and complete.  Hence $(\omega,\Delta(T))\equiv(\Psi(T)(\omega),\eta)$ is also discrete and complete because every point in $(\omega^{<\omega}\setminus T) \times \{0\}$ is $\eta$-separated from everything else by at least $1$. Therefore $\Delta(T) \in \vsd$.

Now let $T\in\IF$. We claim that $M\embed{1,r}M_{\Delta(T)}$. Firstly, the map $\map{r'}{\Psi(T)(\omega)}{T}$, defined by
\[
 r'(x) = \begin{cases} x & \text{if }x \in T,\\
  \varnothing & \text{if }x \notin T,
  \end{cases}
\]
is a $1$-Lipschitz retraction of $(\Psi(T)(\omega),\eta)$ onto $(T,\eta)$, which we extend to a $1$-Lipschitz retraction $\map{r'}{M_{\Delta(T)}\equiv\cl{(\Psi(T)(\omega),\eta)}}{\cl{(T,\eta)}}$. By Lemma \ref{lm:containing_M}, there is an isometric embedding $\map{\phi}{M}{\cl{(T,\eta)}}$ and a $1$-Lipschitz retraction $\map{r}{\cl{(T,\eta)}}{\phi(M)}$. Therefore $\map{r \circ r'}{M_{\Delta(T)}}{\phi(M)}$ is a 1-Lipschitz retraction.
\end{proof}

As an application, we can pinpoint the precise complexity of $\vsd$ and $\vspu$.

\begin{proposition}[{\cite[Proposition 3.13]{smith:27b}}]\label{pr:vsd_vspu_complete}
The sets $\vsd$ and $\vspu$ are $\PI{1}{1}$-complete.
\end{proposition}

\begin{proof} We know that $\vsd$ and $\vspu$ are $\PI{1}{1}$ by Propositions \ref{pr:coanalytic} and \ref{pr:p1u_coanalytic}. Fix a complete separable non-p1u space $M$ and apply Lemma \ref{lm:key} to obtain a continuous map $\map{\Delta}{\Tr}{\vs}$ such that $\Delta(T)\in\vsd$ whenever $T \in \WF$, and $M \embed{1,r} M_{\Delta(T)}$ whenever $T \in \IF$. Thus $\Delta^{-1}(\vsd)=\Delta^{-1}(\vspu)=\WF$, so $\vsd$ and $\vspu$ are $\PI{1}{1}$-hard by Theorem \ref{th:luzin_sierpinski}.
\end{proof}

The next corollary can be compared to the recent result \cite[Theorem 1.1]{beanland:braga:26} which was proved without any use of free spaces. The corollary emerged after a discussion with B.~Braga (whom we thank). We use it below in Proposition \ref{pr:compactly_determined} and may be of independent interest.

\begin{corollary}\label{co:key}
Let $M$ be an infinite-dimensional separable Banach space. Then there is a continuous map $\map{\Delta}{\Tr}{\vs}$ such that $\Delta(T)\in\vsd$ whenever $T \in \WF$, and $M \embed{1,c}\free{M_{\Delta(T)}}$ whenever $T \in \IF$.
\end{corollary}

\begin{proof}
This follows from Lemma \ref{lm:key} and Theorems \ref{th:free_embedding} \ref{eq:embed_retract} and \ref{th:lifting}.
\end{proof}

Our last lemma is a simplified version of \cite[Lemma 3.10]{smith:27b}. It uses Bossard's reduction argument.

\begin{lemma}[{cf.~\cite[Lemma 3.10]{smith:27b}}]\label{lm:bossard_reduction}
Let $A \subseteq \vs$ be a $\SIG{1}{1}$-set such that $d \in A$ whenever $M_d \embed{1,r} M_{d'}$ and $d' \in A$. If $A \neq \vs$ then $\vsd\setminus A \neq \varnothing$.
\end{lemma}

\begin{proof}
Fix $d \in \vs\setminus A$. By Lemma \ref{lm:key} applied to $M:=M_d$, there is a continuous map $\map{\Delta}{\Tr}{\vs}$ such that $\Delta(T)\in\vsd$ whenever $T \in \WF$, and $M_d \embed{1,r} M_{\Delta(T)}$ whenever $T \in \IF$. By hypothesis, it follows that $\Delta(T) \notin A$ whenever $T\in\IF$, so $\Delta^{-1}(A) \subseteq \WF$. By Theorems \ref{th:souslin} and \ref{th:luzin_sierpinski}, there must exist $T \in \WF\setminus\Delta^{-1}(A)$, whence $\Delta(T) \in \vsd\setminus A$.
\end{proof}

%

\subsection{Main results}

Our first result is a generalisation of Theorem \ref{th:universal_1} that we will use to prove both that and Corollary \ref{co:blp_unc_family}.

\begin{theorem}\label{th:B_non-universal_analytic}
Let $A \subseteq \prsb$ be a $\SIG{1}{1}$ set such that $X_\mu$ is non-universal whenever $\mu \in A$. Then there exists $d \in \vsd$ such that $\free{M_d} \not\embed{} X_\mu$ whenever $\mu \in A$.
\end{theorem}

\begin{proof}
Let $\map{\pi}{\prsb\times\prsb}{\prsb}$ be the projection onto the first coordinate. By Lemma \ref{lm:anal_relations} \ref{lm:anal_relations_B_embed}, the set
\[
 A' := \pi(E_\vs \cap (\prsb \times A)) = \set{\mu \in \prsb}{X_\mu \embed{} X_{\mu'} \text{ for some }\mu' \in A}
\]
is $\SIG{1}{1}$, and by Proposition \ref{pr:reduction}
\[
 \Xi^{-1}(A') = \set{d \in \vs}{\free{M_d} \embed{} X_\mu \text{ for some }\mu \in A}
\]
is $\SIG{1}{1}$ as well. By Theorem \ref{th:free_embedding}, $d \in \Xi^{-1}(A')$ whenever $M_d \embed{1,r} M_{d'}$ and $d' \in \Xi^{-1}(A')$. Fix $d' \in \vs$ such that $M_{d'} \equiv c_0$. By hypothesis and Corollary \ref{co:free_c0}, $d' \notin \Xi^{-1}(A')$, else $X_\mu$ is universal for some $\mu \in A$. Hence by Lemma \ref{lm:bossard_reduction}, there exists $d \in \vsd\setminus \Xi^{-1}(A')$.
\end{proof}

\begin{proof}[Proof of Theorem \ref{th:universal_1}]
We prove the contrapositive. Let $X$ be a non-universal infinite-dimensional separable Banach space. Fix $\mu \in \prsb$ such that $X_\mu \equiv X$ and apply Theorem \ref{th:B_non-universal_analytic} to $A:=\{\mu\}$ to obtain $d\in\vsd$ satisfying $\free{M_d} \not\embed{} X$.
\end{proof}

Here is our promised alternative proof of Corollary \ref{co:blp_unc_family}. This is an improvement on the assertions made in \cite[Remark 3.11 (1) and (2)]{smith:27b}.

\begin{proof}[Proof of Corollary \ref{co:blp_unc_family}]
Let $A \subseteq \vspu$ be countable. Then $\free{M_{d'}} \equiv X_{\Xi(d')}$ has the RNP and is non-universal (e.g.~because $L_1 \not\embed{} \free{M_{d'}}$) whenever $d' \in A$. By Theorem \ref{th:B_non-universal_analytic}, there exists $d \in \vsd$ such that $\free{M_d} \not\embed{} \free{M_{d'}}$ whenever $d' \in A$. One can apply transfinite induction to this fact to obtain $d_\alpha \in \vsd$, $\alpha<\omega_1$, such that $\free{M_{d_\beta}} \not\hookrightarrow \free{M_{d_\alpha}}$ whenever $\alpha < \beta < \omega_1$.
\end{proof}

The next result is a Lipschitz counterpart to Theorem \ref{th:B_non-universal_analytic} from which Theorem \ref{th:universal_2} follows easily (we omit the proof as it is just like that of Theorem \ref{th:universal_1}).

\begin{theorem}\label{th:R_non-universal_analytic}
Let $A \subseteq \vs$ be a $\SIG{1}{1}$ set such that $M_{d'}$ is non-universal whenever $d' \in A$. Then there exists $d \in \vsd$ such that $M_d \not\embed{} M_{d'}$ whenever $d' \in A$.
\end{theorem}

\begin{proof}
Similarly to above, by Lemma \ref{lm:anal_relations} \ref{lm:anal_relations_R_embed}, $A':=\set{d \in \vs}{M_d \embed{} M_{d'} \text{ for some }d' \in A}$ is $\SIG{1}{1}$. Fix $d' \in \vs$ such that $M_{d'} \equiv c_0$. By hypothesis and \cite{aharoni:74}, $d' \notin A'$, so by Lemma \ref{lm:bossard_reduction}, there exists $d \in \vsd\setminus A'$.
\end{proof}

The starting point for the proof of Theorem \ref{th:fail_BAP_simple} is Ghawadrah's result that, with respect to Bossard's space $\mathcal{SE}$, the set of closed linear subspaces of $C(2^\omega)$ having the BAP is $\DEL{1}{1}$. As $\se$ is a $\DEL{1}{1}$ subset of $\mathcal{SE}$, and bearing in mind Theorem \ref{th:Borel_iso}, we can translate this into a result about $\prsb$.

\begin{theorem}[\cite{ghawadrah:17}]\label{th:BAP_Borel}
The set $\prsb_{\mathsf{BAP}} :=\set{\mu \in \prsb}{X_\mu \text{ has the BAP}}$ is $\DEL{1}{1}$.
\end{theorem}

\begin{proof}[Proof of Theorem \ref{th:fail_BAP_simple}]
By Theorem \ref{th:BAP_Borel} and Proposition \ref{pr:reduction},
\[
A:=\Xi^{-1}(\prsb_{\mathsf{BAP}}) = \set{d \in \vs}{\free{M_d} \text{ has the BAP}}
\]
is $\DEL{1}{1}$. Fix $d' \in \vs$ such that $M_{d'} \equiv E$, where $E$ is the space of Enflo that fails the AP. By Corollary \ref{co:AP_fail}, $d' \notin A$. By Theorem \ref{th:free_embedding} \ref{eq:embed_retract} and the fact that the BAP is preserved by isomorphisms and passes to complemented subspaces, $A$ satisfies the hypothesis of Lemma \ref{lm:bossard_reduction}, hence there exists $d\in\vsd\setminus A$. Thus $M_{\Delta(T)}$ is discrete and $\free{M_{\Delta(T)}}$ fails the BAP.
\end{proof}

To prove Theorem \ref{th:unif_loc_compact}, we need the next result. While the proof may look involved, the basic idea behind it is an elementary Arzel\'a-Ascoli argument. Recall that $\mathfrak{m}$ denotes Lebesgue measure on $\R$.

\begin{theorem}\label{th:pp1u}
The set $\vsulc \cap \vspu$ is $\SIG{0}{4}$.
\end{theorem}

\begin{proof}
Given $s,m,p,n\in\omega$, $n \geq s,m$, define
\begin{align*}
Q_{s,m,n}&=\set{2^{-n-m-s-1}k}{0 \leq k < 2^n}\\
\quad\text{and}\quad B_{s,m,n}&=\set{F \subseteq Q_{s,m,n}}{2^{-m} \leq 2^{-n}|F|}.
\end{align*}
Given $F \in B_{s,m,n}$ and $\varphi \in \omega^F$, let $A_{s,m,p,n,F,\varphi}$ be the open set of all $d \in \vs$ such that
\begin{equation}\label{eq:varphi_anchor}
d(p,\varphi(x)) < 2^{-s}, \quad x \in F
\end{equation}
and
\begin{align}
2^{-m}|x-y| - (2^{1-m}+1)2^{-n} &< d(\varphi(x),\varphi(y)) \nonumber\\
&< 2^m|x-y| + (2^{m+1}+1)2^{-n}, \quad x,y \in F. \label{eq:varphi_almost_Lipschitz}
\end{align}
Now define the $\PI{0}{4}$ set
\[
 A = \bigcap_{s\in\omega}\bigcup_{m,p\in\omega} \bigcap_{n\in\omega,\,n \geq s,m} \bigcup_{F \in B_{s,m,n}} \bigcup_{\varphi \in \omega^F} A_{s,m,p,n,F,\varphi}.
\]
We claim that $\vsulc\setminus\vspu = \vsulc \cap A$, which implies $\vsulc \cap \vspu = \vsulc\setminus A$. Given that $\vsulc$ is $\SIG{0}{4}$ by Proposition \ref{pr:unif_loc_cpt}, we conclude that $\vsulc \cap \vspu$ is also $\SIG{0}{4}$.

To prove the claim, we first show that $\vs\setminus\vspu \subseteq A$. Indeed, let $d \in \vs\setminus\vspu$. Then $M_d$ admits a curve fragment so there exists $m\in\omega$, a compact set $K\subseteq [0,1]$ and a map $\map{\psi}{K}{M_d}$ such that $\mathfrak{m}(K) \geq 2^{-m}$ and
\begin{equation}\label{eq:varphi_Lipschitz}
2^{-m}|x-y| \leq d(\psi(x),\psi(y)) \leq 2^m|x-y|, \quad x,y \in K.
\end{equation}
We will show that, given $s\in\omega$, there exists $p\in\omega$ such that whenever $n \geq s,m$, we have $d \in A_{s,m,p,n,F_n,\varphi_n}$ for some $F_n \in B_{s,m,n}$ and $\varphi_n \in \omega^{F_n}$. Therefore $d \in A$. (Observe that, despite the fact that $s$ appears before $m$ in the definition of $A$, in this part of the proof, the choice of $m$ is independent of $s$.)

To this end, fix $s\in\omega$, set $a=2^{-m-s-1}$ and define
\[
 K_i = K \cap [ai,a(i+1)], \quad 0 \leq i < a^{-1}.
\]
There exists $i$ such that $\mathfrak{m}(K_i) \geq 2^{-m}a$. Fix this $i$ from now on and let $L$ be the translated compact set $K_i - \min(K_i) \subseteq [0,a]$, which contains $0$. Define $\map{\varphi}{L}{M_d}$ by $\varphi(x)=\psi(x+\min(K_i))$, $x \in L$. Obviously $\varphi$ also satisfies \eqref{eq:varphi_Lipschitz}, so $x \in L$ implies
\[
 d(\varphi(x),\varphi(0)) < 2^mx \leq 2^ma = 2^{-s-1}.
\]
By compactness of $L$ and continuity,
\[
 r:=2^{-s-1} - \sup_{x \in L} d(\varphi(x),\varphi(0)) > 0.
\]
By density of $\omega$ in $M_d$, pick $p\in\omega$ such that $d(p,\varphi(0)) < r$. Then
\begin{equation}\label{eq:psi_anchor}
d(p,\varphi(x)) < 2^{-s-1}, \quad x \in L.
\end{equation}

Given $n\in\omega$, $n \geq s,m$, set
\[
 F_n = \set{x \in Q_{s,m,n}}{L \cap [x,x+2^{-n}a) \neq \varnothing}.
\]
We observe that $F_n \in B_{s,m,n}$ because
\[
 L \subseteq \bigcup_{x \in F_n} L \cap [x,x+2^{-n}a) \cup \{a\},
\]
which implies $2^{-m}a \leq \mathfrak{m}(L) \leq 2^{-n}a|F|$.

We define a map $\varphi_n \in \omega^{F_n}$ as follows. Given $x \in F_n$, let $\cl{x}=\min(L \cap [x,x+2^{-n}a))$ and, by density of $\omega$ in $M_d$, define $\varphi_n(x)$ to be the least $k\in\omega$ such that $d(\varphi(\cl{x}),k) < 2^{-n-1}$.

We verify that each $\varphi_n$ satisfies \eqref{eq:varphi_anchor} and \eqref{eq:varphi_almost_Lipschitz}. First, by \eqref{eq:psi_anchor} and the fact that $n\geq s$,
\[
d(p,\varphi_n(x)) \leq d(p,\varphi(\cl{x})) + d(\varphi(\cl{x}),\varphi_n(x)) < 2^{-s-1}+2^{-n-1} \leq 2^{-s}, \quad x \in F_n,
\]
giving \eqref{eq:varphi_anchor}. Second, given $x,y \in F_n$, we estimate
\begin{align*}
 d(\varphi_n(x),\varphi_n(y)) &\leq d(\varphi_n(x),\varphi(\cl{x}))+d(\varphi(\cl{x}),\varphi(\cl{y}))+d(\varphi(\cl{y}),\varphi_n(y))\\
 &< 2^m|\cl{x}-\cl{y}| + 2^{-n}\\
 &< 2^m(|x-y| + 2^{1-n}a) + 2^{-n} \leq 2^m|x-y| + (2^{m+1}+1)2^{-n},
\end{align*}
and
\begin{align*}
 d(\varphi_n(x),\varphi_n(y)) &\geq d(\varphi(\cl{x}),\varphi(\cl{y})) - d(\varphi_n(x),\varphi(\cl{x})) - d(\varphi(\cl{y}),\varphi_n(y))\\
 &> 2^{-m}|\cl{x}-\cl{y}| - 2^{-n}\\
 &> 2^{-m}(|x-y|-2^{1-n}a) - 2^{-n} \geq 2^{-m}|x-y| - (2^{1-m}+1)2^{-n},
\end{align*}
giving \eqref{eq:varphi_almost_Lipschitz}. Hence $d \in A_{s,m,p,n,F_n,\varphi_n}$ for all $n \geq s,m$. This completes the proof that $\vs\setminus\vspu \subseteq A$.

Conversely, let $d \in \vsulc \cap A$. Fix $s\in\omega$ such that $\cl{B}(i,2^{-s})$ is compact whenever $i \in \omega$. Because $d \in A$, there exist $p,m \in \omega$ such that, whenever $n \geq s,m$, there are $F_n \in B_{s,m,n}$ and $\varphi_n \in \omega^{F_n}$ satisfying $d \in A_{s,m,p,n,F_n,\varphi_n}$. Set $a=2^{-m-s-1}$ and let $d_H$ denote the Hausdorff metric on the space of compact subsets of $[0,a]$. As $d_H$ is compact, there is a compact set $L\subseteq [0,a]$ and $(s,m \leq)\;n_0 < n_1 < n_2 < \ldots$, such that $\lim_{i\to\infty} d_H(F_{n_i},L) = 0$. Our first claim is that $\mathfrak{m}(L) \geq 2^{-m}a$. Suppose otherwise. Then there exist $r \in \omega$ and pairwise disjoint open subintervals $J_q$ of $[0,a]$, $q < r$, such that $b:=\inf\set{|x-y|}{x \in L,\, y\in \bigcup_{q<r} J_q}>0$ and $\sum_{q<r} \mathfrak{m}(J_q) > (1-2^{-m})a$.

Given $n \geq s,m$, let $H_n = Q_{s,m,n} \cap \bigcup_{q<r} J_q$. Observing that $2^{-n}a(|H_n \cap J_q|+2) \geq \mathfrak{m}(J_q)$, $q<r$, we have
\[
(1 - 2^{-m})a < \sum_{q<r}\mathfrak{m}(J_q) \leq \sum_{q<r} 2^{-n}a(|H_n \cap J_q|+2) = 2^{-n}a|H_n| + 2^{1-n}ar.
\]
Set $\ep=\sum_{q<r} \mathfrak{m}(J_q) - (1-2^{-m})a > 0$ and fix $i\in\omega$ such that $d_H(F_{n_i},L) < b$ and $2^{1-n_i}ar < \ep$. We notice that $F_{n_i} \cap H_{n_i} = \varnothing$. This is because if $x \in F_{n_i}$, then $d_H(F_{n_i},L)<b$ implies there is $w \in L$ such that $|x-w| < b$, while $y \in H_{n_i}$ implies $|w-y| \geq b$, giving $x \neq y$. We deduce
\[
2^{-n_i}a|F_{n_i}| \leq a - 2^{-n_i}a|H_{n_i}| \leq a - \sum_{q<r}\mathfrak{m}(J_q) + 2^{1-n_i}ar < 2^{-m}a,
\]
which is not the case. Therefore $\mathfrak{m}(L) \geq 2^{-m}a > 0$.

Next, we claim that there exists a map $\map{\varphi}{L}{M_d}$ satisfying \eqref{eq:varphi_Lipschitz}, which tells us that $d \in \vs\setminus\vspu$. The map $\varphi$ is found using an Arzel\`a-Ascoli argument.  Because $d \in A_{s,m,p,n,F_n,\varphi_n}$ whenever $n \geq s,m$, by \eqref{eq:varphi_anchor} we have
\[
d(p,\varphi_n(x)) < 2^{-s}, \quad x \in F_n,\, n \geq s,m.
\]
Therefore $\bigcup_{n\geq s,m} \ran \varphi_n$ is a subset of the compact set $\cl{B}(p,2^{-s})$. Let $(x_j)_{j\in\omega}$ be a dense sequence of distinct points in $L$. Because $d_H(F_{n_i},L) \to 0$, for each $j\in\omega$ there exist $x_{j,{n_i}} \in F_{n_i}$, $i\in\omega$, such that $\lim_{i\to\infty}x_{j,{n_i}}=x_j$. By compactness and a standard diagonalisation procedure, there are $i_0 < i_1 < i_2 < \ldots$ such that $((\varphi_{n_{i_k}}(x_{j,n_{i_k}}))_{k\in\omega}$ converges in $\cl{B}(p,2^{-s})$ for every $j\in\omega$. Define $\varphi(x_j) = \lim_{k\to\infty}\varphi_{n_{i_k}}(x_{j,n_{i_k}})$, $j\in\omega$. Given $j,j' \in \omega$, using \eqref{eq:varphi_almost_Lipschitz} we can estimate
\begin{align*}
d(\varphi(x_j),\varphi(x_{j'}))&=\lim_{k\to\infty} d(\varphi_{n_{i_k}}(x_{j,n_{i_k}}),\varphi_{n_{i_k}}(x_{j',n_{i_k}}))\\
 &\leq \lim_{k\to\infty} 2^m(|x_{j,n_{i_k}}-x_{j',n_{i_k}}|) + (2^{m+1}+1)2^{-n_{i_k}} = 2^m|x_j-x_{j'}|.
\end{align*}
Similarly, $d(\varphi(x_j),\varphi(x_{j'})) \geq 2^{-m}|x_j-x_{j'}|$. Therefore, after extending $\varphi$ to $L$ in the standard way, it is clear that \eqref{eq:varphi_Lipschitz} is satisfied. This completes the proof of the claim that $\vsulc \cap \vspu = \vsulc\setminus A$ is $\SIG{0}{4}$.
\end{proof}

\begin{proof}[Proof of Theorem \ref{th:unif_loc_compact}]
First note that if $m\in \free{M}$ then $m \in \cl{\aspan}(\delta_M(A))=\free{A}$ for some countable set $A \subseteq M$. Thus, by an elementary argument, if $X$ is a separable Banach space and $X\embed{}\free{M}$, then $X \embed{} \free{M_0}$ for some closed separable subset $M_0 \subseteq M$. For this reason we can assume that $M$ below is separable. Also, obviously, we shall assume that $M$ is infinite.

The set $A: = \vsulc \cap \vspu$ is $\SIG{0}{4}$ by Theorem \ref{th:pp1u}, hence $\Xi(A) \subseteq \prsb$ is $\SIG{1}{1}$ and $X_{\Xi(d')} \equiv \free{M_{d'}}$ has the RNP and is therefore non-universal whenever $d' \in A$. Consequently, by Theorem \ref{th:B_non-universal_analytic}, there exists $d \in \vsd$ such that $\free{M_d} \not\embed{} \free{M_{d'}}$ whenever $d' \in A$.

Now let $M$ be complete uniformly locally compact and p1u. Then $M \equiv M_{d'}$ for some $d' \in A$, so $\free{M_d} \not\hookrightarrow \free{M}$. Finally, suppose that $M$ is uniformly locally compact and $\free{M_d} \cong \free{M}$. We can take the completion of $M$ if necessary, without spoiling uniform local compactness. Then $M$ is also p1u, giving a contradiction.
\end{proof}

\subsection{Other results}

We present some other results that have emerged from this line of investigation. It is our hope that descriptive set-theoretic techniques will provide further insights into the nature of free spaces in the future.

Returning to \cite{basset:25,basset:lancien:prochazka:26}, we can find a countable upper bound for $\Phi(\free{M}) \leq D(\free{M})$ whenever $M$ is complete, separable, uniformly locally compact and p1u.

\begin{proposition}
There exists $\alpha < \omega_1$ such that $\Phi(\free{M}) \leq D(\free{M}) \leq \alpha$ whenever $d \in \vsulc \cap \vspu$. Consequently, we can also obtain the conclusion of Theorem \ref{th:unif_loc_compact} by picking $D$ from Theorem \ref{th:blp_dent_unb} satisfying $D(\free{D})>\alpha$.
\end{proposition}

\begin{proof}
Similarly to above,
\[
A :=\set{\mu \in \prsb}{X_\mu \hookrightarrow X_{\Xi(d)} \text{ for some }d \in \vsulc \cap \vspu}
\]
is $\SIG{1}{1}$. According to \cite[Theorem 4.16 (ii)]{bossard:02}, there exists $\alpha < \omega_1$ such that $D(X_\mu)\leq\alpha$ whenever $\mu \in \mathcal{A}$. Hence $\Phi(\free{M_d}) \leq D(\free{M_d}) = D(X_{\Xi(d)}) \leq \alpha$ whenever $d \in \vsulc \cap \vspu$. The second assertion in the statement of the proposition is obvious.
\end{proof}

Of course, the above result does not tell us the least possible value of $\alpha$. We expect some heavy machinery from Banach space theory would be needed to find it.

Next, we can say something about compactly determined properties, introduced in Section \ref{subsec:approximation}. Several properties besides the AP are known to be compactly determined:~weak sequential completeness, the Schur property, the Dunford-Pettis property, the property of being $\ell_1$-saturated \cite{aliaga:nous:petitjean:prochazka:21}, and the RNP \cite{aliaga:gartand:petitjean:prochazka:22}. As well as the properties covered by Remark \ref{rm:BAP_not_compactly_determined}, we know, from index arguments, that a number of other properties are not compactly determined:~being asymptotically uniformly convex (AUC), being AUC renormable, and having weak-fragmentability index smaller than some fixed $\beta \in (0,\omega_1)$ \cite[Proposition 4.7]{basset:25}. The next result shows that, under some reasonably mild additional assumptions (which are satisfied by all of the above compactly determined properties, and the BAP and MAP), a compactly determined property must be $\PI{1}{1}$-hard.

\begin{proposition}\label{pr:compactly_determined}
Let {\cdet} be a compactly determined property that is satisfied by all finite-dimensional free spaces, is preserved by isometries and passes to $1$-complemented subspaces, but is not satisfied by every separable Banach space. Then
\[
 \vs_{\mathrm{\cdet}}:=\set{d \in \vs}{\free{M_d} \text{ has }\cdet}
\]
is $\PI{1}{1}$-hard.
\end{proposition}

\begin{proof}
Following Remark \ref{rm:BAP_not_compactly_determined}, $\vsd \subseteq \vs_{\mathrm{\cdet}}$. Let $X$ be a separable Banach space that fails {\cdet}. By Corollary \ref{co:key}, there is a continuous map $\map{\Delta}{\Tr}{\vs}$ such that $\Delta(T)\in\vsd$ whenever $T \in \WF$, and $X \embed{1,c}\free{M_{\Delta(T)}}$ whenever $T \in \IF$. Therefore $\WF = \Delta^{-1}(\vs_{\mathrm{\cdet}})$, meaning that $\vs_{\mathrm{\cdet}}$ is $\PI{1}{1}$-hard.
\end{proof}

One of the original motivations of the authors of \cite{godefroy:kalton:03} was to explore how free spaces could be applied to the non-linear theory of Banach spaces. Free spaces are also a rich seam from which examples of Banach spaces can be mined, see for example \cite{veeorg:23}. The next result can be viewed in this way, in the sense that in the course of the proof one obtains (via Theorem \ref{th:discrete_AP}) `coanalytically many' separable free spaces having the AP.

\begin{theorem}[{\cite[Theorem 4.1]{smith:27b}}]\label{th:AP}
The sets
\[
 \prsb_{\textrm{AP}} := \set{\mu \in \prsb}{X_\mu \text{ has the AP}} \quad\text{and}\quad \vs_{\textrm{AP}} := \set{d \in \vs}{\free{M_d} \text{ has the AP}}
\]
are $\PI{1}{1}$-complete.
\end{theorem}

That $\prsb_{\textrm{AP}}$ is $\PI{1}{1}$-hard follows from the fact that $\vs_{\textrm{AP}} = \Xi^{-1}(\prsb_{\textrm{AP}})$ is $\PI{1}{1}$-hard by Proposition \ref{pr:compactly_determined} or \cite[Proposition 3.13]{smith:27b}. The recent preprint \cite{beanland:braga:26} has a different proof of the $\PI{1}{1}$-completeness of $\prsb_{\textrm{AP}}$ that does not involve free spaces.

Given a property {\cdet} of Banach spaces, Proposition \ref{pr:reduction} means that the complexity of  $\prsb_{\mathrm{\cdet}}:=\set{\mu\in\prsb}{X_\mu \text{ has {\cdet}}}$ is at least that of $\vs_{\mathrm{\cdet}}:=\set{d\in\vs}{\free{M_d} \text{ has {\cdet}}}=\Xi^{-1}(\prsb_{\mathrm{\cdet}})$. In some cases, such as when {\cdet} is the RNP or the AP, the complexity is the same. In other, e.g.~when {\cdet} is the Schur property, the complexity is different:~due to \cite[Theorem 4.6]{aliaga:gartand:petitjean:prochazka:22}, $\vs_{\mathrm{Schur}}=\vs_{\mathrm{RNP}}=\vspu$ is $\PI{1}{1}$, but $\prsb_{\mathrm{Schur}}$ is $\PI{2}{1}$-complete, which is strictly more complex \cite[Theorem 1.3]{kurka:18}.

The final result we mention concerns Pe{\l}czy\'nski's universal basis space $\pel$ (see e.g.~\cite[Section 15.3]{albiac:kalton:16}). It is a striking fact, proved using Theorems \ref{th:lifting} and \ref{th:BAP} and Pe{\l}czy\'nski's decomposition method, that $\pel\cong\free{\pel}$ \cite[p.~139]{godefroy:kalton:03}. It is also known for example that $\pel\cong\free{K}$ for a compact metric space $K\subseteq\pel$ having dense linear span \cite[Theorem 1]{garcia-lirola:prochazka:18}. The purpose of \cite{smith:27a} is to determine the precise complexity of the class of all complete metric spaces whose free spaces are isomorphic to $\pel$.

\begin{theorem}[{\cite[Theorem 1.1]{smith:27a}}]\label{th:pel}
 The set $\set{d \in \vs}{\free{M_d} \cong \pel}$ is $\SIG{1}{1}$-complete.
\end{theorem}

We obtain \cite[Proposition 2.5]{bossard:02} as a corollary. This result also implies that the equivalence relation $\sim$ on $\vs$ given by $d\sim d'$ if and only if $\free{M_d} \cong \free{M_{d'}}$ is not a $\DEL{1}{1}$ subset of $\vs\times\vs$, which lends weight to the intuition, alluded to in the Introduction, that classifying separable free spaces up to isomorphism is a difficult problem. It also gives yet another proof of the fact that there exist uncountably many pairwise non-isomorphic separable free spaces. See \cite{smith:27a} for more details.

\section*{Acknowledgments}I am grateful to the Institute for Theoretical Sciences at Westlake University, Hangzhou, China, for hosting the thoroughly engaging 2026 Summer School in `Lipschitz-free Spaces and Metric Geometry', and thank T.~De Pauw and the organizing team for their warm hospitality and support throughout the program. I also wish to thank B.~Braga and G.~Y.~Tan for stimulating discussions that helped me while I was preparing this work. The latter visited University College Dublin to undertake an Overseas Final Year Project \cite{tan:27} from June to December 2026.

\bibliography{westlake}

\end{document}